\documentclass[12pt,longbibliography]{article}

\usepackage[utf8]{inputenc} 
\usepackage[T1]{fontenc}

\usepackage{graphicx}
\usepackage{amsmath}
\usepackage{amsfonts}
\usepackage{mathrsfs}           
\usepackage{amsthm}
\usepackage{amssymb}
\usepackage{color}
\usepackage{enumerate}
\usepackage{comment}

\usepackage[a4paper, margin=2.7cm]{geometry}

\usepackage[colorlinks=true,linkcolor=blue,citecolor=blue,urlcolor=blue,breaklinks]{hyperref}

\usepackage{bbm}

\usepackage{breakurl}
\usepackage{url}

\def\C{\mathbb{C}}
\def\N{\mathbb{N}}
\def\R{\mathbb{R}}

\DeclareMathOperator{\supp}{supp}

\def\d{\,\mathrm{d}}

\newtheorem{thm}{Theorem}[section]
\newtheorem{cor}[thm]{Corollary}
\newtheorem{lem}[thm]{Lemma}
\newtheorem{prp}[thm]{Proposition}

\theoremstyle{definition}
\newtheorem{dfn}[thm]{Definition}
\newtheorem*{standingassumption}{Standing Assumption}
\theoremstyle{remark}
\newtheorem{rem}[thm]{Remark}
\theoremstyle{example}

\title{Intrinsic Ultracontractivity of Schrödinger Semigroups via Weighted Nash Inequalities}

\author{Christoph Schwerdt$^1$ and Ilham Ouelddris$^2$}
\date{%
	$^1$ Institute of Mathematics, University of Rostock,\\
	Ulmenstra\ss e 69, 18 057 Rostock, Germany; \\%
	\ \\
	$^2$ Department of Mathematics, Cadi Ayyad University,\\
	Marrakesh, Morocco; \\%
	\ \\
	\today
}

\begin{document}

\maketitle

\begin{abstract}
We establish sufficient conditions for intrinsic ultracontractivity
of Schrödinger semigroups $(\mathrm{e}^{-tH})_{t \geq 0}$ generated by 
$H=-\Delta+q(x)$ on $\mathrm{L}^{2}( \R^{d} )$ where 
$q \colon \R^{d} \to [0,\infty)$ is a continuous and confining potential. 
In contrast to the classical approach based on logarithmic Sobolev inequalities, 
our method relies on a localized Nash inequality adapted to the ground-state measure. 
This yields an integrability criterion involving the potential $q$ and the associated 
positive ground state $\varphi$. The derivation of the smoothing estimates does 
not rely on positivity improvement, opening up the possibility of extending our 
approach to a more general class of operator semigroups. 
We further derive a sufficient condition
expressed entirely in terms of the potential and a radial majorant. 
By means of examples, we demonstrate that our Nash integrability criterion 
and the classical radial comparison hypothesis are, in general, incomparable.
Finally, we establish that the Nash integrability condition is strictly stronger than Rosen's inequality.
\end{abstract}

\medskip


\newpage

\tableofcontents

\section{Introduction}

\subsection{Main results and outline of the paper}

For $d \in \N$ we always consider the Schrödinger operators
$H = -\Delta+q(x)$ in $\mathrm{L}^{2}( \R^{d} )$,
where $q \colon \R^{d} \to [0,\infty)$ is continuous and confining, which we understand
as 
$$
q(x) \to \infty \qquad ( |x| \to \infty ).
$$
Consequently, the Schrödinger operator $H$, defined by its
associated closed quadratic form, has compact resolvents and a simple lowest
eigenvalue $E_{0} \geq 0$. We denote its strictly positive,
$\mathrm{L}^{2}$-normalized ground state by $\varphi$. Our objective is to define specific growth
conditions of $q$ that imply \emph{intrinsic ultracontractivity} of the Schrödinger semigroup $( e^{-tH} )_{t\geq0}$, i.e.
\begin{equation}\label{eq:intro-IU}
\forall t > 0 \ \exists C_{t} > 0 : \qquad \ \left| e^{-tH}u(x) \right| \leq C_t \varphi(x) \| u \|_{\mathrm{L}^2( \R^{d} )}
\end{equation}
for almost every $x \in \R^{d}$ and every $u \in \mathrm{L}^{2}( \R^{d} )$. Equivalently, the integral kernel
$k(t,x,y)$ of $e^{-tH}$ satisfies an estimate of the form
$$
 0 \leq k(t,x,y)\leq C_t \varphi(x) \varphi(y) \qquad \text{for a.e. } (x,y) \in \R^{d} \times \R^{d}.
$$
Thus, the ground state controls the spatial behaviour of the semigroup at
every positive time. In particular, each $\mathrm{L}^{2}$-normed eigenfunction $v$ of $H$ satisfies
$|v(x)| \leq C_v \varphi(x)$ almost everywhere. \\
\ \\
In the classical approach, \emph{Rosen's inequality}, i.e.
\begin{equation}\label{eq:intro-Rosen}
\forall \varepsilon>0\ \exists \gamma_{\varepsilon} \in \R :
 \qquad -\ln \varphi(x) \leq \varepsilon q(x) + \gamma_{\varepsilon} \qquad ( x \in \R^{d} ),
\end{equation}
provides a route to logarithmic Sobolev inequalities for the ground-state transformed semigroup
\begin{equation}\label{eq:intro-weightedSchrödinger}
\mathrm{e}^{-t\tilde{H}}u (x) = \frac{1}{\varphi(x)} \ \mathrm{e}^{-tH} (\varphi u)(x)
\end{equation}
which in turn lead to intrinsic ultracontractivity of the original Schrödinger semigroup. 
The principal difficulty lies in obtaining sufficiently precise lower bounds 
for $\varphi$. Since the ground state is generally not known explicitly, 
such estimates must be derived from suitable assumptions on the potential $q$. 
Consequently, much of the subsequent development has focused on identifying classes 
of potentials for which Rosen's inequality can be established.\\
\ \\
Our paper presents a different strategy. Rather than deriving intrinsic
ultracontractivity from Rosen's inequality, we start from the classical
Nash inequality, i.e.
$$
\|u\|_2^{2+4/d} \leq C_N \|\nabla u \|_2^2 \|u\|_1^{4/d}.
$$
Nash's inequality relates the $\mathrm{L}^{1}$- and $\mathrm{L}^{2}$-norms 
of a function to its gradient energy. The latter is naturally related to the 
quadratic form associated with $H$. To exploit this connection, we consider the measure
$$
\d\mu(x) = \varphi(x)^2 \d x
$$
and the corresponding weighted Lebesgue spaces $\mathrm{L}^{p}_{\mu}( \R^{d} )$.
To study intrinsic ultracontractivity we focus on the ground-state transformed semigroup 
\eqref{eq:intro-weightedSchrödinger} on $\mathrm{L}^{2}_{\mu}( \R^{d} )$.  
The main difficulty is that the classical Nash inequality is formulated with respect to the 
regular Lebesgue measure, whereas intrinsic ultracontractivity requires 
smoothing estimates in these weighted Lebesgue spaces. We overcome this difficulty by combining a 
localized Nash inequality with estimates involving the confining potential. The resulting 
weighted Nash inequality yields an $\mathrm{L}^{1}_{\mu}$ - $\mathrm{L}^{2}_\mu$ estimate 
for the  ground-state transformed Schrödinger semigroup operators $e^{-t\tilde{H}}$ at every 
positive time. By self-adjointness and duality, we obtain the 
corresponding $\mathrm{L}^{2}_{\mu}$ - $\mathrm{L}^{\infty}_{\mu}$ estimate and 
hence intrinsic ultracontractivity of the original Schrödinger semigroup $(e^{-tH})_{t \geq 0}$.\\
\ \\
Our main result, Theorem \ref{Main_Theorem}, states that the integrability criterion
\begin{equation}\label{intro:gen_Nash_integrability}
\int^{\infty} \frac{1}{s\beta(s)} \d s < \infty
\end{equation}
of the auxiliary function $\beta$ given by
$$
\beta (s) = \frac{1}{2} \sup \left\{ Q(R) \ : \ R \geq R_{0}, a_{d}^{-d/2} m(2R)^{-2} Q(R)^{d/2} \leq s \right\}
$$
for a specific constant $a_{d} > 0$ and functions
$$
m(R) = \inf_{|x| \leq R} \varphi(x) \ \text{and} \ Q(R) = \inf_{|x| \geq R} q(x)
$$ 
implies intrinsic ultracontractivity of the Schrödinger semigroup $( \mathrm{e}^{-tH} )_{t \geq 0}$.
The classical approach via logarithmic Sobolev inequalities is based on differentiating
$$
s \longmapsto \| \mathrm{e}^{-s \tilde{H}}u \|_{p(s),\mu}, \qquad p(s) \to \infty \quad (s\to t).
$$
The resulting expressions involve noninteger powers and logarithms of $\mathrm{e}^{-s\tilde{H}}u$,
so that the argument is initially carried out for nonnegative functions $u$, making use of the positivity 
improving property of the semigroup. Our approach, however, applies directly to 
complex-valued functions and does not rely on positivity improvement in the derivation of the smoothing 
estimates. This opens up the possibility of extending our approach to a more general class of operator semigroups.\\
\ \\
Subsequently, we derive a more concrete 
sufficient condition involving only the potential $q$ and a suitable radial upper bound $W$. 
In particular, suppose $q$ allows the definition of an auxiliary
upper bounding and increasing $C^{1}$-function $W \colon [R_{0},\infty) \to (0,\infty)$ with
$$
 q(x) \leq W(|x|) \quad (|x| \geq R_{0})
$$
for a specific radius $R_{0} \geq 0$ such that $W$ satisfies
\begin{equation*}
\begin{aligned}
\text{i)} \quad & \frac{W^{\prime}(r)}{W(r)^{3/2}} \to 0 \quad (r \to \infty),\\[1ex]
\text{ii)}\quad & \int_{R_0}^{\infty} \frac{\sqrt{W(2R)}}{Q(R)} \d R < \infty,\\[1ex]
\text{iii)}\quad & \int_{R_0}^{\infty} \frac{W'(R)}{W(R)Q(R)} \d R < \infty.
\end{aligned}
\end{equation*}
Then our second main result, Theorem \ref{th:criterion}, establishes intrinsic ultracontractivity of 
$( \mathrm{e}^{-tH} )_{t \geq 0}$. This condition is particularly convenient for applications 
and allows several classical examples to be treated by elementary growth estimates.\\
\ \\
We investigate the relation between our sufficient conditions for intrinsic ultracontractivity and the radial 
comparison hypothesis of Alziary and Tak\'a\v{c} \cite{AlziaryTakac09}. Although both approaches cover several 
important classes of Schrödinger potentials, their sufficient conditions are, in general, incomparable. We demonstrate 
this by constructing a nonradial potential satisfying our potential criterion but not their radial comparison hypothesis in 
Proposition \ref{prop:oscillatory_counterexample}. 
Conversely, in Proposition \ref{prp:q=e^r}, we exhibit an exponentially growing potential satisfying their hypothesis for which even our abstract 
Nash integrability condition \eqref{intro:gen_Nash_integrability} fails. These examples illustrate the complementary 
nature of the two approaches.\\
\ \\
Finally, we investigate the relation between our integrability condition 
\eqref{intro:gen_Nash_integrability} and Rosen's inequality \eqref{eq:intro-Rosen}. 
We prove that the former implies the latter, while the converse fails even for smooth polynomial potentials. 
Thus, the two approaches are related, but the Nash integrability condition imposes a genuinely stronger 
restriction on the potential and its ground state than Rosen's inequality alone.\\
\ \\
The paper is organized as follows. Section \ref{Definition_h_H} recalls the basic properties of Schrödinger forms and 
semigroups and introduces the ground-state transformed semigroup on weighted Lebesgue spaces. In 
Section \ref{sec:Main_Theorems}, we establish a 
localized weighted Nash inequality and derive our abstract integrability criterion for intrinsic ultracontractivity. 
Section \ref{sec:Criterion_q} provides a sufficient condition expressed entirely in terms of the potential and a 
suitable radial majorant, together with a comparison to the framework of \cite{AlziaryTakac09}. 
In Section \ref{sec:examples}, we apply our criterion to several 
classes of Schrödinger potentials and demonstrate by means of two examples that our sufficient conditions and 
those of Alziary and  Tak\'a\v{c} in \cite{AlziaryTakac09} are incomparable. Section \ref{sec:Rosen_inequality} 
investigates the relation between our 
Nash integrability condition and Rosen's inequality. Finally, Appendix \ref{Appendix_comparison_principle} recalls 
Agmon's version of the comparison principle used in our ground-state estimates.

\subsection{Earlier work on intrinsic ultracontractivity}

The systematic study of intrinsic ultracontractivity goes back to
Davies and Simon \cite{DaviesSimon84}. Their work established
fundamental results for Schrödinger operators and Dirichlet
Laplacians and demonstrated, in particular, the significance of
the growth of the potential at infinity. For example, the Schrödinger semigroup 
associated to the harmonic oscillator $H=-\Delta+|x|^2$ is not intrinsically
ultracontractive, whereas sufficiently faster growing potentials
can yield this property. Further results and a comprehensive
treatment of ultracontractivity and heat kernel estimates may
be found in Davies \cite{Davies1985, Davies07}. The corresponding
theory for Schrödinger operators on domains was investigated
by Ba\~nuelos \cite{Banuelos1991}, who also established
connections between intrinsic ultracontractivity and estimates
for eigenfunctions.\\
\ \\
An important aspect of intrinsic ultracontractivity is its
relationship with the spectral properties of Schrödinger
operators. In particular, intrinsic ultracontractivity implies
that every eigenfunction is dominated in absolute value by a
constant multiple of the positive ground state. The asymptotic
behaviour of eigenfunctions and positive solutions of
Schrödinger equations has therefore played a central role
in the development of the theory. Related investigations
include the work of Hoffmann-Ostenhof \cite{HoffmannOstenhof1990} 
on the asymptotic decay of solutions and that of Murata \cite{Murata1995}, 
who studied conditions on the potential in connection with intrinsic
ultracontractivity and related spectral properties.
Further results concerning eigenfunction estimates and
maximum principles were obtained by Pinchover
\cite{Pinchover1999}. Gross \cite{Gross1975} provided 
a central method for proving intrinsic ultracontractivity
by using logarithmic Sobolev inequalities which are implied by Rosen's inequality
in \cite{Rosen1976}.\\
\ \\
Another direction of research has focused on comparison methods and asymptotic 
estimates for positive solutions of Schrödinger equations. In a series of papers,
Alziary, Fleckinger and Tak\'a\v{c} 
\cite{AlziaryFleckingerTakac1999, AlziaryFleckingerTakac2001, AlziaryFleckingerTakac2007}
investigated positivity properties, maximum and anti-maximum principles. Related 
results concerning pointwise lower bounds and compactness in spaces
defined by the ground state were obtained by Alziary and Tak\'a\v{c} \cite{AlziaryTakac1997,AlziaryTakac2007}.
These investigations emphasize the importance of comparison principles and the asymptotic behaviour
of positive solutions for understanding the spectral properties of Schrödinger operators.\\
\ \\
A further development was obtained by Alziary and Tak\'a\v{c} \cite{AlziaryTakac09}, who established
sufficient conditions for intrinsic ultracontractivity for a class of confining potentials that 
need not be radially symmetric. Their argumentation uses Rosen's inequality and logarithmic Sobolev inequalities. 
A central assumption is a radial comparison hypothesis controlling the potential between suitable expressions 
involving auxiliary radial functions. More precisely, with
$$
I_{W}(r)= \int_{r_{0}}^{r} \sqrt{W(s)} \d s,
$$
their hypothesis requires, for all sufficiently large $|x|$, an estimate of the form
\begin{equation}\label{eq:Takac_bounding}
I_{W}(|x|) P \bigl( \ln I_{W}(|x|) \bigr) \leq q(x) \leq W(|x|),
\end{equation}
where $W$ is a suitable radial majorant and $P$ is a positive increasing function subject to additional
assumptions, including
$$
\int^{\infty} \frac{1}{P(s)} \d s < \infty.
$$
The full hypothesis also imposes regularity and asymptotic conditions on $W$. Although this framework
allows nonradial potentials, its verification involves auxiliary functions and radial comparisons that may
be difficult to arrange for concrete examples. Their results thus provide a close connection between the 
growth of the potential, the asymptotic behaviour of the ground state and intrinsic ultracontractivity.\\
\ \\
A related approach to ultracontractivity is based on Nash-type and super-Poincaré inequalities. Wang 
\cite{Wang2000} introduced super-Poincaré inequalities in the study of the essential spectrum and 
established their relation to ultracontractivity. Subsequently, Bakry, Bolley, Gentil and Maheux 
\cite{BakryBolleyGentilMaheux2012} employed weighted Nash inequalities to obtain non-uniform heat kernel estimates.
Chen and Wang \cite{ChenWang2016} investigated intrinsic ultracontractivity of Feynman–Kac semigroups 
generated by $L-V$, where $L$ is associated with the symmetric nonlocal Dirichlet form
$$
D(f,f) = \int_{\R^{d}}\int_{\R^{d}} |f(x)-f(y)|^{2}J(x,y) \d x \d y.
$$
Their approach is based on intrinsic super-Poincaré inequalities and ground-state estimates derived from the 
properties of the jump kernel $J$. In particular, for kernels satisfying
$$
J(x,y) \asymp \frac{\mathbf{1}_{\{|x-y|\leq 1\}}}{|x-y|^{d+\alpha}} + \mathrm{e}^{-|x-y|^\gamma} \mathbf{1}_{\{|x-y|>1\}},
$$
with $\alpha\in(0,2)$ and $\gamma\in(1,\infty)$, they establish intrinsic ultracontractivity for potentials 
$V(x)=|x|^\theta$ if and only if $\theta>1$. However, the classical Laplacian for $L$ is not covered by their framework,
since the Dirichlet form in \cite[(1.1)--(1.2)]{ChenWang2016} is purely nonlocal.\\
\ \\
In our setting, the local structure of the Dirichlet form allows us to employ the classical Nash inequality 
through localization, while the ground-state estimates are obtained by Agmon's comparison principle. The resulting 
potential criterion involves the exterior potential infimum $Q(R)$ and a radial majorant $W(R)$, in particular 
through the integrability condition
$$
\int_{R_0}^{\infty}
\frac{\sqrt{W(2R)}}{Q(R)}\,\mathrm{d}R<\infty.
$$

\section{Preliminaries} \label{Definition_h_H}

\begin{standingassumption}
Throughout this article, let $d \in \N$ and consider the Schrödinger operator
$H=-\Delta+q(x)$ in $\mathrm{L}^2(\R^d)$,
where $q \colon \R^{d} \to [0,\infty)$ is continuous and confining, i.e.
$$
q(x) \to \infty \qquad (|x| \to \infty).
$$
These assumptions will be understood throughout without further mention. 
Additional growth conditions on $q$, required to establish intrinsic ultracontractivity
of the associated Schrödinger semigroup $(\mathrm{e}^{-tH})_{t\geq0}$, will be 
specified in the corresponding results.
\end{standingassumption}

\subsection{Schrödinger forms and semigroups}

By $\mathrm{L}^{2}( \R^{d} )$ we denote the set of measurable functions 
$u \colon \R^{d} \to \C$ with 
$$
\int_{\R^{d}} |u(x)|^{2} \ \mathrm{d}x < \infty.
$$

\begin{dfn}\label{definition_h}
The domain $D(h)$ of a \textit{Schrödinger form} $h$ in $\mathrm{L}^{2}\left( \R^{d} \right)$ is given by 
\begin{equation}
D(h) = \left\{  u \in H^{1} ( \R^{d} ) \ : \ q^{\frac{1}{2}}u \in  \mathrm{L}^{2}(\R^{d}) \right\}.
\end{equation}
For $u,v \in D(h)$ we define $h$ by
\begin{equation}
h(u,v) = \left\{ \sum_{j = 1}^{d} \langle \partial_{j} u , 
\partial_{j} v \rangle \right\} + \langle q^{\frac{1}{2}}u, q^{\frac{1}{2}}v \rangle
\end{equation}
where $\langle \cdot , \cdot \rangle$ denotes the inner product of $\mathrm{L}^{2}(\R^{d})$.
\end{dfn} 
\ \\
We equip $D(h)$ with the form norm
\begin{equation}
\| u \|_{h} = \left(  h(u,u) + \langle u,u \rangle \right)^{1/2} = \left( \| u \|_{H^{1}(\R^{d})}^{2} + 
\| q^{1/2} u \|_{\mathrm{L}^{2}(\R^{d})}^{2} \right)^{1/2}
\end{equation}
for $u \in D(h)$ which turns $D(h)$ into a Hilbert space with $C_{c}^{\infty}\left( \R^{d} \right) \subseteq D(h)$. \\

\begin{dfn}
The operator $H$ associated with $h$ is defined by
\begin{equation}
D(H) = 
\left\{  u \in  D(h) \ | \  
\exists v \in \mathrm{L}^{2} ( \R^{d} ) \ : \  h(u,w) = \langle v, w \rangle \ \text{for every } 
w \in D(h) \right\}
\end{equation}
and, for $u \in D(H)$, we set $Hu = v$. We call $H$ a \textit{Schrödinger operator}.
\end{dfn}
\ \\
The Schrödinger operator $H$ is self-adjoint with
$\sigma(H) \subseteq [0,\infty)$ such that $-H$ generates a self-adjoint contraction semigroup
$(\mathrm{e}^{-tH})_{t \geq 0}$ on $\mathrm{L}^{2} ( \R^{d} )$. 

\begin{lem}\label{positivity_improving}
For every $t > 0$, the operator $\mathrm{e}^{-tH}$ is positivity improving, i.e.
$$
0 \leq u \in \mathrm{L}^{2} ( \R^{d} ), \ u \neq 0 \implies   \mathrm{e}^{-tH}u > 0 \ \text{a. e. in} \ \R^{d}.
$$
\end{lem}

\begin{proof}
Since $q$ is continuous and non-negative, the Feynman–Kac formula applies. The positivity improving 
property of $\mathrm{e}^{-tH}$ then follows from \cite[Remark 4.4]{CARMONA1979}.
\end{proof}

\begin{lem}\label{lem:ground_state_exists}
The Schrödinger operator $H$ has a smallest eigenvalue $E_{0} \in [0,\infty)$ with a strictly positive 
eigenfunction $\varphi$ with $\| \varphi \|_{2} = 1$. We call $\varphi$ the \textit{ground state} of $H$.
\end{lem}

\begin{proof}
Since $q(x)\to\infty$ as $|x|\to\infty$, the embedding
$
( D(h),\|\cdot\|_h ) \hookrightarrow \mathrm{L}^{2} ( \R^{d} )
$
is compact; see also \cite{ReedSimon78}. Indeed, this follows
from the Rellich--Kondrachov theorem on bounded domains
together with the estimate
$$
\int_{|x|\geq R}|u(x)|^2 \d x \leq  \frac{h(u,u)}{\inf_{|x|\geq R}q(x)},
$$
valid for all sufficiently large $R>0$.
By the representation theorem for closed forms \cite[Chapter VI, Section 2]{Kato66}, the resolvent
$(H+I)^{-1}$ maps $\mathrm{L}^2( \R^d )$ continuously into $D(h)$. Consequently, the compactness of 
the embedding implies that $(H+I)^{-1}$ is compact.\\
\ \\
Hence, $H$ has compact resolvent and its spectrum consists
of a sequence of eigenvalues of finite multiplicity
tending to infinity. In particular, $E_0=\min\sigma(H)$ is an eigenvalue.
For $t>0$ the operator $\mathrm{e}^{-tH}$ is self-adjoint, real and
positivity improving by Lemma \ref{positivity_improving}. Finally, the claim follows by \cite[Theorem 10.11]{Teschl09}.
\end{proof}

\begin{lem}\label{ground_state_continuous} \
\begin{enumerate}[a)]
\item The ground state $\varphi$ admits a locally Hölder continuous representative on $\R^{d}$.

\item This representative is strictly positive at every point of $\R^{d}$.
\end{enumerate}
\end{lem} 

\begin{proof}
\begin{enumerate}[a)]
\item Let $R>0$ be arbitrary but fixed and denote
$$
B_{R}(0) \ = \ \left\{ x \in \R^{d} \ : \ |x| < R \right\}.
$$
The ground state $\varphi$ is a weak solution of the eigenvalue equation
$$
(H - E_{0}) \varphi = 0
$$ 
in $B_{R}(0)$. Since $q$ is locally bounded, elliptic regularity implies that 
$\varphi$ is locally Hölder continuous in $B_{R}(0)$; see \cite[Theorem 8.22, p. 200]{GilbargTrudinger01}.
Since $R>0$ was arbitrary, $\varphi$ admits a locally Hölder continuous representative on $\R^{d}$.

\item Since $\varphi \geq 0$ and $\varphi \not\equiv 0$,
there exists $y \in \R^{d}$ with $\varphi(y) > 0$. For arbitrary $x\in\R^{d}$, choose $R>0$
sufficiently large such that $x,y \in B_{R/4}(x)$.
By the Harnack inequality \cite[Theorem 8.20]{GilbargTrudinger01},
we obtain
$$
0 < \varphi(y) \leq \sup_{B_{R/4}(x)}\varphi \leq C \inf_{B_{R/4}(x)} \varphi \leq C \varphi(x).
$$
Consequently, $\varphi(x)>0$ for every $x \in \R^{d}$.
\end{enumerate}
\end{proof}

\subsection{Weighted Schrödinger semigroups}

Following \cite[Section 4.2]{Davies07}, we introduce the weighted Lebesgue 
spaces $\mathrm{L}^{p}_{\mu}( \R^{d} )$ for $p \in [1,\infty]$ as well as the weighted 
Schrödinger semigroup $( \mathrm{e}^{-t\tilde{H}} )_{t \geq 0}$ on $\mathrm{L}^{2}_{\mu}( \R^{d} )$
for the ground state $\varphi$ of Lemma \ref{lem:ground_state_exists} and Lemma \ref{ground_state_continuous}.

\begin{dfn} \
\begin{enumerate}[a)]
\item Define the probability measure $\mu$ on $\R^{d}$ by $\d \mu(x) = \varphi (x)^{2} \d x$.

\item For every $p \in [1,\infty)$, a \textit{weighted Lebesgue space} $\mathrm{L}_{\mu}^{p}( \R^{d} )$
is the set of measurable functions $u \colon \R^{d} \to \C$ satisfying
$$
\int_{\R^{d}} |u(x)|^{p} \d \mu(x) = \int_{ \R^{d} } |u(x)|^{p} \ \varphi (x)^{2} \d x < \infty.
$$ 

\item For every $p\in[1,\infty)$, the norm in $\mathrm{L}_{\mu}^{p}( \R^{d} )$ is given by
$$
\| u \|_{p, \mu} = \left( \int_{\R^{d}} |u(x)|^{p} \d \mu(x) \right)^{\frac{1}{p}}
$$
for $u \in \mathrm{L}_{\mu}^{p}( \R^{d} )$. Since $\varphi > 0$, the measures $\mu$ and the Lebesgue 
measure have the same null sets. We define $\mathrm{L}^{\infty}_{\mu}(\R^{d}) = \mathrm{L}^{\infty}(\R^{d})$ 
equipped with $\|u\|_{\infty, \mu} = \| u \|_{\infty}$.
\end{enumerate}
\end{dfn}

\begin{lem}
For every $p \in [1,\infty]$, the weighted space $\mathrm{L}_{\mu}^{p}( \R^{d} )$ is a Banach space. 
\end{lem}

\begin{proof}
Let $p\in[1,\infty)$ and define
$J_{p} \colon \mathrm{L}_{\mu}^{p}( \R^{d} ) \longrightarrow \mathrm{L}^{p}( \R^{d} )$ by
$J_{p} u = \varphi^{2/p} u$. Then
$$
\|J_{p} u\|_{L^p(\mathbb{R}^d)}^p =  
\int_{\R^{d}} | u(x) |^{p} \varphi(x)^2 \d x  = \int_{\R^{d}} |u(x)|^{p} \d \mu(x) = \|u\|_{p,\mu}^{p}.
$$
Since $\varphi$ is strictly positive everywhere in $\R^{d}$, the map $J_{p}$ is surjective with inverse
$$
J_{p}^{-1}v = \varphi^{-2/p}v.
$$
Thus $J_{p}$ is an isometric isomorphism from $\mathrm{L}_{\mu}^{p}(\R^{d})$ onto 
$\mathrm{L}^{p}( \R^{d} )$.
Consequently, $\mathrm{L}_{\mu}^{p}(\R^{d})$ is complete.
For $p=\infty$, the assertion follows from $\mathrm{L}_{\mu}^{\infty}( \R^{d} ) = \mathrm{L}^{\infty}( \R^{d} )$.
\end{proof}

\begin{dfn}
The \textit{weighted Schrödinger semigroup} 
$(\mathrm{e}^{-t\tilde{H}})_{ t \geq 0 }$ is defined by
\begin{equation}
\mathrm{e}^{-t\tilde{H}}u (x)  = \frac{1}{\varphi(x)}\ \mathrm{e}^{-tH}(\varphi u) (x)
\end{equation}
for $u \in \mathrm{L}^{2}_{\mu}(\R^{d})$ and almost every $x \in \R^{d}$.
Its generator is given by 
\begin{equation}
-\tilde{H}u \ = \ - \frac{1}{\varphi} H (\varphi u) 
\end{equation} 
for $u \in D( \tilde{H}) = \varphi^{-1} D\left( H \right) \subseteq \mathrm{L}^{2}_{\mu}(\R^{d})$. 
Here and in the following, we use the notation
$$
\varphi^{-1}D(H) = \left\{ \varphi^{-1} v \ : \ v\in D(H) \right\}.\\
$$
\end{dfn}

\medskip

\begin{rem}
For $u,v\in \mathrm{L}^{2}_{\mu}(\R^{d})$ and $t \geq 0$, the
self-adjointness of $\mathrm{e}^{-tH}$ gives
$$
\left\langle \mathrm{e}^{-t\tilde{H}}u,v \right\rangle_{\mu} = \left\langle \mathrm{e}^{-tH}(\varphi u), \varphi v \right\rangle
 = \left\langle  \varphi u,\mathrm{e}^{-tH}(\varphi v) \right\rangle
 = \left\langle u, e^{-t\tilde{H}}v \right\rangle_{\mu}.
$$
Moreover, $\mathrm{e}^{-t\tilde{H}}$ is contractive in $\mathrm{L}_{\mu}^{2}( \R^{d} )$ since
$$
\| \mathrm{e}^{-t\tilde{H}}u \|_{2,\mu} \ = \ \| \mathrm{e}^{-tH}(\varphi u) \|_{\mathrm{L}^{2}( \R^{d} )} 
\ \leq \ \| \varphi u \|_{\mathrm{L}^{2}( \R^{d} )} \ = \ \| u \|_{2,\mu}.\\
$$
\end{rem}

\begin{thm}[$\mathrm{L}_{\mu}^{1}$ - contractivity]\label{Contraction_weightedSemigroup} \ \\
 For every $t \geq 0$, $\mathrm{e}^{-t\tilde{H}}$ admits a unique extension to a contraction in 
$\mathrm{L}_{\mu}^{1}(\R^{d})$.\\
\end{thm}

\begin{proof} Let $t \geq 0$ and $u \in \mathrm{L}_{\mu}^{2}(\R^{d})$ be arbitrary but fixed.
Since $\mathrm{e}^{-tH}$ is positive and $\varphi>0$, we have
\begin{align*}
& \| \mathrm{e}^{-t\tilde{H}}u \|_{1, \mu} = \int_{\R^{d}} |\mathrm{e}^{-t\tilde{H}}u | \d \mu (x) 
\leq \int_{\R^{d}} \mathrm{e}^{-t\tilde{H}} |u| \d \mu (x) = \left\langle  \mathrm{e}^{-tH} (\varphi |u|) , \varphi \right\rangle \\
\ \\
& = \left\langle \varphi |u|,  \mathrm{e}^{-tH} \varphi \right\rangle 
= \left\langle \varphi |u|,   \mathrm{e}^{-tE_{0}} \varphi \right\rangle
=  \mathrm{e}^{-tE_{0}} \int_{\R^{d}} |u| \d \mu(x) \leq \| u \|_{1,\mu} 
\end{align*}
where $\mathrm{e}^{-tH} \varphi = \mathrm{e}^{-tE_{0}} \varphi$ and $E_{0} \geq 0$. Consequently, the claim is implied 
because $\mathrm{L}_{\mu}^{2}(\R^{d})$ is a dense subset of $\mathrm{L}_{\mu}^{1}(\R^{d})$.
\end{proof}

\section{Intrinsic ultracontractivity via Nash inequality}\label{sec:Main_Theorems}

To establish intrinsic ultracontractivity of $(\mathrm{e}^{-tH})_{t \geq 0}$, we prove the
$\mathrm{L}^{1}_{\mu}$ - $\mathrm{L}^{2}_{\mu}$ - boundedness of 
the weighted Schrödinger semigroup operators $\mathrm{e}^{-t\tilde{H}}$ at every time $t > 0$. 
A common approach to obtaining such smoothing estimates is based on Nash's inequality 
in $\R^{d}$, i.e.
\begin{equation}\label{eq:Nash}
\| v \|_{2}^{2+4/d} \leq C_{N} \| \nabla v \|_{2}^{2} \| v \|_{1}^{4/d}
\end{equation}
for the Nash constant $C_{N} > 0$ and every 
$v \in H^{1}(\R^{d}) \cap \mathrm{L}^{1}(\R^{d})$, see \cite[Theorem 12.3.2]{Arendt06}.  
If we focus on weighted Lebesgue spaces in \eqref{eq:Nash}, we obtain
\begin{equation*}
\| u \|_{2, \mu}^{2+4/d} = \| \varphi u \|_{2}^{2+4/d} \leq C_{N} \| \nabla (\varphi u) \|_{2}^{2} \| \varphi u \|_{1}^{4/d}
\leq C_{N} h(\varphi u, \varphi u) \left( \int_{\R^{d}} |u| \varphi \d x \right)^{4/d}
\end{equation*}
for every $\varphi u \in D(h) \cap \mathrm{L}^{1}(\R^{d})$. But since the weighted $\mathrm{L}^{1}_{\mu}$-norm involves 
$\varphi^2$, the classical Nash inequality does not directly yield the desired estimate in terms of weighted Lebesgue spaces. 
By separating the interior and exterior $\mathrm{L}^{2}$-mass we establish the weighted Nash inequality
\begin{equation}\label{eq:genNash}
\beta( \| u \|_{2, \mu}^{2} ) \| u \|_{2, \mu}^{2} \leq h(\varphi u, \varphi u)
\end{equation}
for $\| u \|_{1, \mu} \leq 1$, $\varphi u \in D(h)$ and $\| u \|_{2, \mu}^{2} \geq S(R_{0})$ for a specific constant 
$S(R_{0})$ and an auxiliary function $\beta$.  
The interior contribution is controlled by a localized version of the classical Nash inequality, 
using the local boundedness of $1/\varphi$ ensured by Lemma \ref{ground_state_continuous}, while the exterior contribution 
is controlled by the potential energy.\\

\begin{dfn}\label{dfn:eta}
For a given radius $R > 0$ let $\eta_{R} \in C_{c}^{\infty}( \R^{d} )$ with
\begin{equation*}
\begin{aligned}
\text{a)} \quad & 0 \leq \eta_{R} \leq 1,\\[1ex]
\text{b)}\quad & \eta_{R} = 1 \text{ on } B_{R}(0),\\[1ex]
\text{c)}\quad & \supp \eta_{R} \subset B_{2R}(0), \\[1 ex]
\text{d)}\quad & |\nabla \eta_{R} | \leq 2/R.
\end{aligned}
\end{equation*}
\end{dfn} 

\begin{dfn}[Ground state minimum function] \ \\
We call $m(R) = \min_{|x| \leq R} \varphi(x)$ for $R \geq 0$ the ground state minimum function.
\end{dfn}

\begin{lem}[Local $\mathrm{L}^{1}$-control]\label{lem:L1_control} \ \\
Let $R > 0$ and $u \in \mathrm{L}^{1}_{\mu}(\R^{d})$. Then
$\| \eta_{R} \varphi u \|_{1} \leq m(2R)^{-1} \| u \|_{1, \mu}$.
\end{lem}

\begin{proof}
Notice that $m(2R) > 0$ is implied by Lemma \ref{ground_state_continuous}. So,
$$
\| \eta_{R} \varphi u \|_{1} = \int_{|x| \leq 2R} \eta_{R} |u| \varphi \d x \leq 
\frac{1}{m(2R)} \int_{|x| \leq 2R} \eta_{R} |u| \varphi^{2} \d x \leq \frac{1}{m(2R)} \| u \|_{1, \mu}.
$$
\end{proof}

\begin{lem}[Gradient estimation]\label{lem:Gradient_estimation} \ \\
Let $u \in \mathrm{L}^{2}_{\mu}(\R^{d})$ such that $\varphi u \in D(h)$. Then
$$
\| \nabla (\eta_{R} \varphi u )\|_{2}^{2} \leq 2 h(\varphi u, \varphi u) + \frac{8}{R^{2}} \|u\|_{2, \mu}^{2}.
$$
\end{lem}

\begin{proof}
By a simple use of the product rule we obtain
$$
\nabla (\eta_{R} \varphi u ) = \eta_{R} \nabla (\varphi u) + (\nabla \eta_{R}) \varphi u.
$$
Since $|a+b|^{2} \leq 2|a|^2 + 2 |b|^{2}$ we conclude to
$$
| \nabla (\eta_{R} \varphi u ) |^{2} \leq 2 \eta_{R}^{2} \cdot | \nabla (\varphi u) |^{2} + 2 |\varphi u|^{2} \cdot | \nabla \eta_{R}|^{2}.
$$
Consequently,
$$
\| \nabla (\eta_{R} \varphi u ) \|_{2}^{2} \leq 2 \| \nabla (\varphi u) \|_{2}^{2} + \frac{8}{R^{2}} \| \varphi u \|_{2}^{2}
\leq  2 h(\varphi u, \varphi u) + \frac{8}{R^{2}} \|u\|_{2, \mu}^{2}.
$$
\end{proof}

\begin{dfn}[Exterior potential infimum] \ \\
We call $Q(R) = \inf_{|x| \geq R} q(x)$ for $R \geq 0$ the exterior potential infimum.
\end{dfn}

\begin{lem}[Control of the exterior by $q$]\label{lem:control_exterior} \ \\
Let $R > 0$ and $u \in \mathrm{L}^{2}_{\mu}(\R^{d})$ such that $\varphi u \in D(h)$. Then
$$
Q(R) \int_{|x| \geq R} |u|^{2} \d \mu(x) \leq h(\varphi u, \varphi u).
$$
\end{lem}

\begin{proof}
$$
h(\varphi u, \varphi u) \geq \int_{|x| \geq R} q(x) |\varphi u|^{2} \d x \geq Q(R) \int_{|x| \geq R} |\varphi u|^{2} \d x 
= Q(R) \int_{|x| \geq R} |u|^{2} \d \mu(x). 
$$
\end{proof}

\begin{thm}[Local Nash-alternative]\label{thm:Nash_alternative} \ \\
Let $R > 0$ and $C_{N}$ be the Nash constant in \eqref{eq:Nash}. Furthermore, let
 $u \in \mathrm{L}^{2}_{\mu}(\R^{d})$ such that $\| u \|_{1, \mu} \leq 1$ 
and $\varphi u \in D(h)$. Then either
$$
\begin{aligned}
\text{a)}\quad &
h(\varphi u,\varphi u)
\geq \frac12 Q(R)\|u\|_{2,\mu}^{2},
\\[1ex]
\text{or}\qquad
\text{b)}\quad & h(\varphi u,\varphi u) \geq a_d \ m(2R)^{4/d}\|u\|_{2,\mu}^{2+4/d} - \frac{4}{R^2}\|u\|_{2,\mu}^{2}
\end{aligned}
$$
is true for $a_{d} = 1/(C_{N}4^{1+1/d})$.
\end{thm}

\begin{proof} Suppose $h(\varphi u, \varphi u) < \frac{1}{2}Q(R) \| u \|_{2, \mu}^{2}$. Consequently, $Q(R) > 0$.
\begin{enumerate}[i)]
\item Lemma \ref{lem:control_exterior} implies
$$
\int_{|x| \geq R} |u|^{2} \d \mu(x) \leq \frac{h(\varphi u, \varphi u)}{Q(R)} < \frac{1}{2} \| u \|_{2, \mu}^{2} 
= \frac{1}{2} \int_{\R^{d}} |u|^{2} \d \mu(x).
$$
Hence,
$$
\| \eta_{R} \varphi u \|_{2}^{2} \geq \int_{|x| \leq R} |u|^{2} \d \mu(x) > \frac{1}{2} \int_{\R^{d}} |u|^{2} \d \mu(x) = 
\frac{ \|u\|_{2, \mu}^{2} }{2}.
$$
\item The classical Nash-inequality \eqref{eq:Nash} gives
$$
\| \eta_{R} \varphi u \|_{2}^{2 + 4/d} \leq C_{N} \| \nabla (\eta_{R} \varphi u ) \|_{2}^{2} \ \| \eta_{R} \varphi u \|_{1}^{4/d}.
$$
Furthermore, Lemma \ref{lem:L1_control} implies 
$$
 \| \eta_{R} \varphi u \|_{1} \leq  \frac{1}{m(2R)} \|  u \|_{1, \mu} \leq \frac{1}{m(2R)}
$$
and by Lemma \ref{lem:Gradient_estimation} we obtain
$$
\| \nabla (\eta_{R} \varphi u ) \|_{2}^{2} \leq 2 h(\varphi u, \varphi u) + \frac{8}{R^{2}} \|u\|_{2, \mu}^{2}.
$$ 
Consequently,
$$
2^{-1-2/d}  \|u\|_{2, \mu}^{2 + 4/d} \leq C_{N} \left(  2 h(\varphi u, \varphi u) + \frac{8}{R^{2}} \|u\|_{2, \mu}^{2} \right) 
\left( \frac{1}{m(2R)} \right)^{4/d}.
$$
\item Finally,
$$
h(\varphi u, \varphi u) \geq \underbrace{\frac{1}{C_{N}4^{1+1/d}}}_{= a_{d}} m(2R)^{4/d}   \|u\|_{2, \mu}^{2 + 4/d} - 
\frac{4}{R^{2}} \|u\|_{2, \mu}^{2}.
$$
\end{enumerate}
\end{proof}

\begin{dfn} \label{beta_dfn} \
\begin{enumerate}[a)]
\item Let $R_{0} > 0$ be sufficiently large such that 
$$
\frac{4}{R^{2}} \leq \frac{1}{2} Q(R)
$$
holds for every $R \geq R_{0}$ which is possible since $q(x) \to \infty$ for $|x| \to \infty$.
\item Define $S(R) = a_{d}^{-d/2} m(2R)^{-2} Q(R)^{d/2}$ for $R \geq R_{0}$ and $a_{d} = 1/(C_{N}4^{1+1/d})$
where $C_{N}$ is the Nash constant in \eqref{eq:Nash}. Then define $\beta \colon [S(R_{0}),\infty) \to (0,\infty)$ by
\begin{equation}
\beta (r) = \frac{1}{2} \sup \left\{ Q(R) \ : \ R \geq R_{0}, S(R) \leq r \right\}. 
\end{equation}
\end{enumerate}
\end{dfn}

\begin{rem} \label{S_nondecreasing} \
\begin{enumerate}[a)]
\item For $r \geq S(R_{0})$ fixed and $R \geq R_{0}$ with
$$
a_{d}^{-d/2} m(2R)^{-2} Q(R)^{d/2} = S(R) \leq r
$$
we conclude that $Q(R) \leq a_{d}r^{2/d}m(2R_{0})^{4/d}$. Hence $\beta (r)$ is well defined.
\item The function $S$ is nondecreasing with $S(R) \to \infty$ for $R \to \infty$ since
$$
S(R) = a_{d}^{-d/2} m(2R)^{-2} Q(R)^{d/2} \geq a_{d}^{-d/2} \varphi(0)^{-2} Q(R)^{d/2}.
$$ 
\end{enumerate}
\end{rem}

\begin{thm}[Weighted Nash inequality]\label{thm:weighted_Nash_inequality} \ \\
Let $u \in \mathrm{L}^{2}_{\mu}(\R^{d})$ with $\| u \|_{1, \mu} \leq 1$, $S(R_{0}) \leq \| u \|_{2, \mu}^{2}$ 
and $\varphi u \in D(h)$. Then 
$$
h(\varphi u, \varphi u) \geq \beta ( \| u \|_{2, \mu}^{2} ) \| u \|_{2, \mu}^{2}.
$$ 
\end{thm}

\begin{proof}
For every $R \geq R_{0}$ with $S(R) \leq \| u \|_{2, \mu}^{2}$ we obtain
\begin{align*}
a_{d} m(2R)^{4/d} \| u \|_{2, \mu}^{2 + 4/d} - \frac{4}{R^{2}} \| u \|_{2, \mu}^{2} & = 
\left( a_{d} m(2R)^{4/d} \| u \|_{2, \mu}^{4/d} - \frac{4}{R^{2}} \right) \| u \|_{2, \mu}^{2} \\
& \geq \left( a_{d} m(2R)^{4/d} a_{d}^{-1} m(2R)^{-4/d} Q(R) - \frac{1}{2}Q(R) \right) \| u \|_{2, \mu}^{2} \\
& = \frac{1}{2} Q(R)  \| u \|_{2, \mu}^{2}.
\end{align*}
Hence, Theorem \ref{thm:Nash_alternative} implies
$$
h(\varphi u, \varphi u) \geq \frac{1}{2}Q(R) \| u \|_{2, \mu}^{2}
$$
for $R \geq R_{0}$ with $S(R) \leq \| u \|_{2, \mu}^{2}$. Consequently,
$$
h(\varphi u, \varphi u) \geq \frac{1}{2} \sup \left\{ Q(R) : R \geq R_{0}, S(R) \leq \| u \|_{2, \mu}^{2} \right\}
 \| u \|_{2, \mu}^{2} = \beta ( \| u \|_{2, \mu}^{2} ) \| u \|_{2, \mu}^{2}.
$$
\end{proof}

\begin{thm}\label{thm:L^1_L^2}
Let $u \in D(\tilde{H})$ with $\| u \|_{1, \mu} = 1$ and let $q$ satisfy 
\begin{equation}\label{gen_Nash_integrability}
\int_{S(R_{0})}^{\infty} \frac{1}{s\beta(s)} \d s < \infty
\end{equation}
for $S(R_{0})$ and $\beta$ from Definition \ref{beta_dfn}.
Then, for every $t > 0$, there exists a constant $C_{t} > 0$, independent of $u$, such that $\| e^{-t\tilde{H}} u \|_{2, \mu} \leq C_{t}$.
\end{thm}

\begin{proof} Notice that either $\| e^{-t\tilde{H}} u \|_{2, \mu}^{2} \leq S(R_{0})$ holds for every $t > 0$ or 
\begin{equation}\label{eq:S(R_0)_lower_bound}
\exists t_{0} > 0 : \| e^{-t_{0} \tilde{H}} u \|_{2, \mu}^{2} > S(R_{0}). 
\end{equation}
In the first case we simply set $C_{t} = \sqrt{S(R_{0})}$ for every $t > 0$.\\
\ \\
Suppose \eqref{eq:S(R_0)_lower_bound} is true. 
\begin{enumerate}[i)]
\item Define $G \colon [S(R_{0}), \infty) \to [0,\infty)$ by
$$
G(r) = \frac{1}{2} \int_{r}^{\infty} \frac{1}{s \beta(s)} \d s. 
$$
Since $\beta$ is positive and nondecreasing, $G$ is locally absolutely continuous and strictly decreasing with
$$
G'(r)=-\frac{1}{2r\beta(r)}
$$
for almost every $r>S(R_0)$. Moreover, \eqref{gen_Nash_integrability} implies $G(r) \to 0$ for $r\to\infty$.
\item For every $s \in [0, t_{0}]$ we obtain
$$
\| e^{- s\tilde{H}} u \|_{2, \mu}^{2} \geq \| e^{-(t_{0} - s)\tilde{H}} e^{- s\tilde{H}}  u \|_{2, \mu}^{2} =  
\| e^{-t_{0}\tilde{H}} u \|_{2, \mu}^{2} > S(R_{0}). 
$$
Moreover, $\| e^{- s\tilde{H}} u \|_{1, \mu} \leq \| u \|_{1, \mu} = 1$ and 
$$
\varphi e^{- s\tilde{H}} u \in \varphi D(\tilde{H}) = D(H) \subset D(h).
$$
Since \(G\) is locally absolutely continuous and $s\mapsto\|e^{-s\widetilde H}u\|_{2,\mu}^2$ is continuously 
differentiable and decreasing, the chain rule applies almost everywhere. 
By Theorem \ref{thm:weighted_Nash_inequality}, we obtain
\begin{align*}
\frac{\d}{\d s} G( \| e^{- s\tilde{H}} u \|_{2, \mu}^{2} ) & = - \left( 2 \| e^{- s\tilde{H}} u \|_{2, \mu}^{2} 
\beta ( \| e^{- s\tilde{H}} u \|_{2, \mu}^{2} ) \right)^{-1} \frac{\d}{\d s} \left( \| e^{- s\tilde{H}} u \|_{2, \mu}^{2} \right) \\
& =  - \left( 2 \| e^{- s\tilde{H}} u \|_{2, \mu}^{2} \beta ( \| e^{- s\tilde{H}} u \|_{2, \mu}^{2} ) \right)^{-1}
\left( - 2 h(\varphi e^{- s\tilde{H}} u, \varphi e^{- s\tilde{H}} u ) \right) \\
& \geq 1
\end{align*}
for almost every $s \in (0, t_{0})$. Consequently,
\begin{equation} \label{eq:G_t0}
G( \| e^{- t_{0}\tilde{H}} u \|_{2, \mu}^{2} ) \geq 
\int_{0}^{t_{0}} \frac{\d}{\d s} G( \| e^{- s\tilde{H}} u \|_{2, \mu}^{2} ) \d s \geq t_{0} > 0.
\end{equation}
Since $G$ is continuous and strictly decreasing with $G(r)\to 0$ as $r\to\infty$, it admits a strictly decreasing inverse
$$
G^{-1} \colon (0, G(S(R_{0}))] \longrightarrow [S(R_{0}), \infty).
$$
Applying $G^{-1}$ to \eqref{eq:G_t0} yields
$$
\| e^{- t_{0} \tilde{H}}u \|_{2, \mu} \leq \left( G^{-1}(t_{0}) \right)^{1/2} = C_{t_{0}},
$$
which proves the claim.
\end{enumerate}
\end{proof}

\begin{cor}\label{cor:L^1_L^2}
Let $u \in \mathrm{L}_{\mu}^{1}( \R^{d} )$ and let $q$ satisfy \eqref{gen_Nash_integrability}. Then
$$
\forall t > 0 \ \exists C_{t} > 0 : \| e^{- t\tilde{H}} u \|_{2, \mu} \leq C_{t} \| u \|_{1, \mu}.
$$
\end{cor}

\begin{proof} Let $t > 0$ be arbitrary but fixed.
\begin{enumerate}[i)]
\item For every $u \in D(\tilde{H})$ we obtain
$$
\| e^{- t\tilde{H}} u \|_{2, \mu} \leq C_{t} \| u \|_{1, \mu}
$$
for a constant $C_{t} > 0$ by Theorem \ref{thm:L^1_L^2}.
\item Let $u \in \mathrm{L}_{\mu}^{2}( \R^{d} )$. Then there exists a sequence $(u_{n})_{n \in \N} \subset D(\tilde{H})$
such that
$$
\| u_{n} - u \|_{2, \mu} \to 0 \qquad (n \to \infty),
$$
since $\tilde{H}$ is densely defined in $\mathrm{L}_{\mu}^{2}( \R^{d} )$. Consequently, 
$$
\| e^{- t\tilde{H}}  u_{n} - e^{- t\tilde{H}}  u \|_{2, \mu} \to 0 \quad \text{ and } \quad \| u_{n} - u \|_{1, \mu} \to 0
$$
for $n \to \infty$ where the latter is implied by Cauchy Schwarz inequality. Consequently,
$$
\| e^{- t\tilde{H}} u \|_{2, \mu} \leq C_{t} \| u \|_{1, \mu}.
$$
\item Let $u \in \mathrm{L}_{\mu}^{1}( \R^{d} )$. Define
$$
u_{n} = 1_{|u| \leq n} \ u \in  \mathrm{L}_{\mu}^{\infty}( \R^{d} ) \subset  \mathrm{L}_{\mu}^{2}( \R^{d} ).
$$
Then, $u_{n} \to u$ pointwise almost everywhere in $\R^{d}$ and $|u_{n} - u| \leq 2 |u|$. The dominated convergence
theorem implies
$$
\| u_{n} - u \|_{1, \mu} \to 0 \qquad (n \to \infty).
$$
Consequently, $(e^{- t\tilde{H}} u_{n})_{n \in \N}$ is Cauchy in $\mathrm{L}_{\mu}^{2}( \R^{d} )$ since
$$
\| e^{- t\tilde{H}} u_{n} - e^{- t\tilde{H}} u_{m} \|_{2, \mu} \leq C_{t} \| u_{n} - u_{m} \|_{1, \mu}.
$$
Define $h_{t} = \lim_{n \to \infty} e^{- t\tilde{H}} u_{n} \in \mathrm{L}_{\mu}^{2}( \R^{d} )$. We have to show that
$e^{- t\tilde{H}} u \in \mathrm{L}_{\mu}^{1}( \R^{d} )$ is contained in $\mathrm{L}_{\mu}^{2}( \R^{d} )$ as well.
This is implied by
\begin{align*}
\| e^{- t\tilde{H}} u - h_{t} \|_{1, \mu} & \leq  \| e^{- t\tilde{H}} u - e^{- t\tilde{H}} u_{n} \|_{1, \mu} + 
\| e^{- t\tilde{H}} u_{n} - h_{t} \|_{1, \mu} \\
& \leq \| u - u_{n}\|_{1, \mu} + \| e^{- t\tilde{H}} u_{n} - h_{t} \|_{2, \mu} \to 0
\end{align*}
for $n \to \infty$. Finally, $e^{- t\tilde{H}} u = h_{t}$ almost everywhere and
$$
\| e^{- t\tilde{H}} u \|_{2, \mu} = \lim_{n \to \infty} \| e^{- t\tilde{H}} u_{n} \|_{2, \mu} \leq 
C_{t} \lim_{n \to \infty} \| u_{n} \|_{1, \mu} = C_{t} \| u \|_{1, \mu}.
$$ 
\end{enumerate}
\end{proof}

\begin{thm}\label{Main_Theorem}
If $q$ satisfies \eqref{gen_Nash_integrability}, then $(\mathrm{e}^{-tH})_{ t \geq 0 }$ 
with $H=-\Delta + q(x)$ is intrinsic ultracontractive in $\mathrm{L}^{2}(\R^{d})$, i.e.
$$
\forall t > 0 \ \exists C_{t} > 0 \ : \ \left| \mathrm{e}^{-tH}u (x) \right| \ \leq \ C_{t} \varphi(x) \| u \|_{2}
$$
almost everywhere in $\R^{d}$ for every $u \in \mathrm{L}^{2}(\R^{d})$.
\end{thm}

\begin{proof}
Let $t > 0$ be arbitrary but fixed and let $S(t)$ be the adjoint of 
$$
\mathrm{e}^{-t\tilde{H}} \in \mathcal{L}\left( \mathrm{L}_{\mu}^{1}(\R^{d}), \mathrm{L}_{\mu}^{2}(\R^{d}) \right)
$$
in the sense of Corollary \ref{cor:L^1_L^2}. Then 
$$
S(t) \in \mathcal{L}\left( \mathrm{L}_{\mu}^{2}(\R^{d}), \mathrm{L}_{\mu}^{\infty}(\R^{d}) \right).
$$
For $u,v \in \mathrm{L}_{\mu}^{2}(\R^{d})$ we obtain
\begin{equation}
\langle u, \mathrm{e}^{-t\tilde{H}}v \rangle_{\mu} = \langle \mathrm{e}^{-t\tilde{H}} u, v \rangle_{\mu}
= \langle u, S(t) v \rangle_{\mu}
\end{equation}
where we used the self-adjointness of $\mathrm{e}^{-t\tilde{H}}$ in $\mathrm{L}_{\mu}^{2}(\R^{d})$ for the 
first equation and understand $u$ as an element of $\mathrm{L}_{\mu}^{1}(\R^{d})$ in the second equation.
This is possible since $\mathrm{L}_{\mu}^{2}(\R^{d})$ is a subset of $\mathrm{L}_{\mu}^{1}(\R^{d})$ as $\mu$
is a probability measure on $\R^{d}$. Consequently, 
$$
S(t) = \mathrm{e}^{-t\tilde{H}}
$$
in $\mathrm{L}_{\mu}^{2}(\R^{d})$ which implies 
$\mathrm{e}^{-t\tilde{H}} \in  \mathcal{L}\left( \mathrm{L}_{\mu}^{2}(\R^{d}), \mathrm{L}_{\mu}^{\infty}(\R^{d}) \right)$
and
\begin{equation}
\left| \mathrm{e}^{-tH} (\varphi u) (x) \right| \ \leq \ C_{t} \varphi(x) \| \varphi u \|_{2} 
\end{equation}
for every $u \in \mathrm{L}_{\mu}^{2}(\R^{d})$ by the definition of  $\mathrm{e}^{-t\tilde{H}}$. Finally setting
$$
u = v/\varphi \in \mathrm{L}_{\mu}^{2}(\R^{d})
$$ 
for $v \in \mathrm{L}^{2}(\R^{d})$ proves the claim.
\end{proof}

\begin{rem}[Comparison with the logarithmic Sobolev approach]\label{rem:positivity_HG} \ \\
The classical approach via logarithmic Sobolev inequalities is based on differentiating the time-dependent norm 
$\| \mathrm{e}^{-s\tilde{H}}u \|_{p(s),\mu}$, where $p(s) \to \infty$ as $s \to t$. The resulting expressions involve 
noninteger powers and logarithms of $\mathrm{e}^{-s\tilde{H}}u$, so that the argument is initially carried out for 
nonnegative functions $u$, making use of the positivity improving property of the semigroup. In contrast, our approach 
relies on differentiating the squared $\mathrm{L}^2_{\mu}$-norm and thus applies directly to complex-valued functions. 
Provided that a strictly positive eigenfunction, weighted $\mathrm{L}^1_{\mu}$-contractivity and a suitable weighted 
Nash inequality are available, this argument extends to self-adjoint contraction semigroups without the 
positivity improving property.
\end{rem}

\section{Criterion for Schrödinger potentials $q$}\label{sec:Criterion_q}

We give a sufficient condition for the generalized integrability condition $(\ref{gen_Nash_integrability})$ 
that is stated entirely in terms of the Schrödinger potential $q$. Suppose $q$ allows the definition of an auxiliary
upper bounding and increasing $C^{1}$-function $W \colon [R_{0},\infty) \to (0,\infty)$ with
\begin{equation} \label{eq:majorant}
 q(x) \leq W(|x|) \quad (|x|\geq R_0)
\end{equation}
for the radius $R_{0}$ from Definition \ref{beta_dfn} such that 
\begin{equation}\label{eq:criterion}
\begin{aligned}
\text{i)} \quad & \frac{W^{\prime}(r)}{W(r)^{3/2}} \to 0 \quad (r \to \infty),\\[1ex]
\text{ii)}\quad & \int_{R_0}^{\infty} \frac{\sqrt{W(2R)}}{Q(R)} \d R < \infty,\\[1ex]
\text{iii)}\quad & \int_{R_0}^{\infty} \frac{W'(R)}{W(R)Q(R)} \d R < \infty.
\end{aligned}
\end{equation}
Remember that $Q(R) = \inf_{|x| \geq R} q(x)$ for $R \geq 0$ is the exterior potential infimum.

\begin{lem}[Ground-state lower bound]\label{lem:Agmon} \ \\
Under \eqref{eq:majorant} and \eqref{eq:criterion}, there are constants $K > 1$ and $c>0$ such that
\begin{equation}\label{eq:ground}
 \varphi(x) \geq 
c \exp \left(- K \int_{R_{0}}^{|x|} \sqrt{W(s)} \d s\right) \qquad ( |x| \geq R_{0} ).
\end{equation}
\end{lem}

\begin{proof}
Let $K > 1$ be arbitrary but fixed. For $r \geq R_{0}$, define 
$$
G(r)= K \int_{R_{0}}^{r} \sqrt{W(s)} \d s
$$ 
and $\psi(x)=\mathrm{e}^{- G(|x|)}$. Direct radial differentiation gives
\begin{align*}
\frac{\Delta\psi(x)}{\psi(x)} & = G^{\prime}(r)^2-G^{\prime \prime}(r)-\frac{d-1}{r}G^{\prime}(r) \\
 & = K^{2} W(r) - \frac{K}{2} \frac{W'(r)}{\sqrt{W(r)}} - K \frac{d-1}{r} \sqrt{W(r)}
\end{align*}
for $r=|x| > R_{0}$. Hence
$$
\Delta \psi (x) = W(|x|) \psi(x) \left( K^{2} - \frac{K}{2} \frac{W'(|x|)}{W(|x|)^{3/2}} - K \frac{d-1}{|x| \sqrt{W(|x|)} } \right)
$$
for $|x| > R_{0}$. Due to $K > 1$, 
$$
\Delta\psi \geq W\psi \geq q\psi
$$ 
holds outside a sufficiently large ball.  Thus $\psi$ is a subsolution of $H$ in 
$$
\Omega_{R} = \{ x \in \R^{d} \ : \ |x| > R \}
$$
for $R > R_{0}$ sufficiently large. On the other hand, 
the ground state $\varphi$ is a supersolution of $H$ in $\Omega_{R}$ by $(-\Delta+q)\varphi = E_{0} \varphi \geq 0$.
Agmon's comparison argument (\ref{comparision_principle}) holds by Remark \ref{Remark_comparision_principle} 
since $\varphi$ and $\psi$ are both continuous and
$$
 N^{-2} \int_{N \leq |x| \leq \kappa N} \psi(x)^2 \d x \leq C_{\kappa} N^{d-2} \mathrm{e}^{-2cN} \longrightarrow 0
$$
for each fixed $\kappa>1$. Hence Agmon's comparison principle yields $\psi \leq C \varphi$ in $\Omega_{R}$ for a 
constant $C > 0$, proving \eqref{eq:ground} for sufficiently small constant $c > 0$ due to continuity of the
involved functions.
\end{proof}

\begin{thm}[A Schrödinger potential  $q$ criterion]\label{th:criterion} \ \\
The conditions \eqref{eq:majorant} and \eqref{eq:criterion} imply \eqref{gen_Nash_integrability} of 
Theorem \ref{Main_Theorem}. Consequently, the Schrödinger semigroup 
$( \mathrm{e}^{-tH} )_{ t \geq 0 }$ is intrinsic ultracontractive in $\mathrm{L}^{2}(\R^{d})$.
\end{thm}

\begin{proof} \
\begin{enumerate}[i)]
\item We focus on $\beta (r) = \frac{1}{2} \sup \left\{ Q(R) \ : \ R \geq R_{0}, S(R) \leq r \right\}$ for $r \geq S(R_{0})$.
\item By Lemma \ref{lem:Agmon} we obtain
$$
\exists c > 0 \forall x \in \R^{d}, |x| \geq R_{0} \ : \ \varphi(x) \geq c e^{-G(|x|)}
$$
where $G(r)= K \int_{R_{0}}^{r} \sqrt{W(s)} \d s$. For $R \geq R_{0}$ we have
\begin{align*}
\min_{R_{0} \leq |x| \leq 2R} \varphi(x) & \geq c \min_{R_{0} \leq |x| \leq 2R} \exp \left( - K \int_{R_{0}}^{|x|} \sqrt{W(s)} \d s\right) \\
& = c \exp \left( - K \int_{R_{0}}^{2R} \sqrt{W(s)} \d s\right) = c  e^{-G(2R)}.
\end{align*}
Furthermore,
$$
\min_{|x| \leq R_{0}} \varphi(x) = m(R_{0}) \geq m(R_{0}) \exp \left( - K \int_{R_{0}}^{2R} \sqrt{W(s)} \d s\right) 
= m(R_{0}) e^{-G(2R)}
$$
holds for every $R \geq R_{0}$. 
Consequently, we obtain
\begin{equation}\label{eq:m-bound}
 m(2R) = \min \left( \min_{|x| \leq R_{0}} \varphi(x), \min_{R_{0} \leq |x| \leq 2R} \varphi(x) \right)  \geq k e^{-G(2R)}
\end{equation}
for every $R \geq R_{0}$ and $k > 0$ sufficiently small.
\item Moreover, for $|x| = R \geq R_{0}$ we have
\begin{equation}\label{eq:Q-bound}
Q(R) = \inf_{|y| \geq R} q(y) \leq q(x) \leq W(|x|) = W(R).
\end{equation}
\item  Using \eqref{eq:m-bound} and \eqref{eq:Q-bound} we conclude
\begin{equation}\label{eq:F}
 S(R) = a_{d}^{-d/2} m(2R)^{-2} Q(R)^{d/2} \leq C \mathrm{e}^{2G(2R)}W(R)^{d/2}
\end{equation}
for $R \geq R_{0}$ with a suitable constant $C > 0$. Define the right-hand side by
$$
F(R) = C \mathrm{e}^{2G(2R)}W(R)^{d/2} \qquad (R \geq R_{0}).
$$
Notice that $F$ is continuous and strictly increasing.
\item Let $s\geq F(R_{0})$ and set $R=F^{-1}(s) \geq R_{0}$. By \eqref{eq:F} we obtain
$
S(R) \leq F(R) = s. 
$
Hence $R$ is an admissible radius in the definition of $\beta(s)$. In particular,
\begin{equation}\label{eq:beta-bound}
\beta(s)\geq \frac{1}{2}Q(R) = \frac{1}{2} Q(F^{-1}(s)).
\end{equation}
Consequently,
$$
\int_{F(R_{0})}^{\infty} \frac{1}{s\beta(s)} \d s \leq 2 \int_{R_{0}}^{\infty} \frac{F'(R)}{F(R)Q(R)} \d R
= 2 \int_{R_{0}}^{\infty} \frac{4K\sqrt{W(2R)}+\frac d2 W'(R)/W(R)}{Q(R)} \d R.
$$
The last expression is finite by \eqref{eq:criterion}. 
\item Finally, for $S(R_{0}) \leq s \leq F(R_{0})$ we have
$$
\beta(s) = \frac{1}{2} \sup \{ Q(R) \ : \ R \geq R_{0}, S(R) \leq s \}  \geq \frac{Q(R_{0})}{2} > 0.
$$
The remaining bounded interval from $S(R_{0})$ to $F(R_{0})$ therefore contributes a finite amount. 
This proves \eqref{gen_Nash_integrability}.
\end{enumerate}
\end{proof}
At first glance Theorem \ref{th:criterion} might give the impression that the Schrödinger semigroup associated
to the quantum harmonic oscillator $q(x) = |x|^{2}$ could be intrinsic ultracontractive.
However, this particular Schrödinger semigroup is the most prominent example that is not intrinsic ultracontractive. 
Next, we see that \eqref{eq:criterion} does not hold for confining potentials $q$ with $0 \leq q(x) \leq |x|^{2}$ for large $|x|$.

\begin{prp}\label{prp:harmonic_oszillator}
If $q \colon \R^{d} \to [0,\infty)$ is continuous and confining with 
$$
0 \leq q(x) \leq |x|^{2} \qquad \text{ for } \qquad |x| \geq R_{0},
$$
then \eqref{eq:criterion} will always fail for any admissible choice of $W$. 
\end{prp}

\begin{proof}
For every admissible majorant $W$ of $q$ we conclude
$$
Q(R) \leq q(x) \leq W(2R) 
$$
for $|x| = 2R$ and $R \geq R_{0}$. Consequently,
$$
\int_{R_{0}}^{\infty} \frac{\sqrt{W(2R)}}{Q(R)} \d R \geq \int_{R_{0}}^{\infty} \frac{\sqrt{Q(R)}}{Q(R)} \d R 
= \int_{R_{0}}^{\infty} \frac{1}{\sqrt{Q(R)}} \d R \geq \int_{R_{0}}^{\infty} \frac{1}{R} \d R = \infty
$$
since $Q(R) = \inf_{|x| \geq R} q(x) \leq R^{2}$ holds for $R \geq R_{0}$.
\end{proof}

\begin{rem}[Comparison with Alziary and Tak\'a\v{c} \cite{AlziaryTakac09}] \ \\
It is worth pointing out a connection between \eqref{eq:majorant} and \eqref{eq:criterion} on the one hand
and the radial comparison hypothesis $(H_q)$ by Alziary and Tak\'a\v{c} \cite{AlziaryTakac09} on the other hand.
For comparison, we use the notation $W$ also for the radial majorant appearing in their hypothesis.
Under hypothesis $(H_q)$ there exists a continuous, strictly increasing function $P$ satisfying
$$
\int^{\infty} \frac{1}{P(t)} \d t < \infty
$$
such that, for sufficiently large $R$,
\begin{equation}\label{eq:H_q}
I_{W} (R) P( \ln I_{W} (R) ) \leq q(x) \leq W(R), \qquad |x|=R,
\end{equation}
where
$$
I_{W}(R) = \int_{R_0}^{R} \sqrt{W(s)} \d s.
$$
The lower comparison estimate implies
$$
Q(R) \geq I_{W} (R) P( \ln I_{W} (R) ).
$$
Consequently,
$$
\int_{R_1}^\infty \frac{\sqrt{W(R)}}{Q(R)} \d R \leq \int_{R_1}^\infty \frac{I_{W}'(R)}{ I_{W}(R)P(\ln I_{W}(R)) } \d R
 = \int_{\ln I_{W}(R_{1})}^\infty \frac{1}{P(t)} \d t <\infty
$$
for $R_{1}$ sufficiently large. Thus, the integrability requirement imposed on $P$ in $(H_q)$ yields an integral estimate 
closely related to condition \eqref{eq:criterion} of Theorem \ref{th:criterion}. There is, however, an important distinction: 
our criterion involves $W(2R)$ instead of $W(R)$ and imposes additional conditions on the radial majorant. 
Therefore, the preceding observation does not establish an implication between the two sets of hypotheses.
As the examples in Section \ref{sec:examples} demonstrate, neither set of sufficient conditions implies the other.
Moreover, 
$$
-\ln(\varphi (x) ) \leq K \int_{R_{0}}^{|x|} \sqrt{W(s)} \d s - \ln(c) = K I_{W}(|x|) - \ln(c)
$$
is implied by our Lemma \ref{lem:Agmon} for $|x| > R_{0}$. Proposition 5.1 in \cite{AlziaryTakac09} introduces
the auxiliary function $P$ to conclude to Rosen's inequalities, i.e.
$$
\forall \varepsilon > 0 \exists \gamma(\varepsilon) > 0 \ : \ -\ln(\varphi (x) )  \leq \varepsilon q(x) + \gamma(\varepsilon)
$$
for every $x \in \R^{d}$, if $q$ satisfies \eqref{eq:H_q}. Although both approaches rely on lower estimates for the 
ground state, their subsequent arguments differ substantially. Alziary and Tak\'a\v{c} employ these estimates to 
establish Rosen's inequality and subsequently derive intrinsic ultracontractivity through logarithmic Sobolev inequalities. 
In contrast, our method establishes the required smoothing estimates directly from a localized weighted Nash inequality. 
Moreover, Rosen's inequality is a consequence of our integrability condition, as shown in Section \ref{sec:Rosen_inequality}, 
rather than an ingredient of our proof.
\end{rem}

\section{Examples}\label{sec:examples}

We apply Theorem \ref{th:criterion} to several classes of Schrödinger potentials which were already considered 
in the literature, in particular by Alziary and Tak\'a\v{c} \cite{AlziaryTakac09}. We demonstrate that the corresponding 
conditions for intrinsic ultracontractivity can be verified directly through elementary growth estimates, without 
constructing the auxiliary functions $P$ and $I_{W}$ in the radial comparison approach \eqref{eq:Takac_bounding}. 
We consider polynomial and logarithmic growth conditions, including anisotropic potentials, and conclude with 
two examples demonstrating that neither our weighted Nash criterion nor the radial comparison hypothesis 
of Alziary and Tak\'a\v{c} implies the other.

\begin{cor}[Two power envelopes]\label{cor:powers} \ \\
Let $2<a\leq b<2(a-1)$ and suppose 
\begin{equation}\label{eq:powers}
 c |x|^a\leq q(x)\leq C |x|^b
\end{equation}
for large $|x|$. Then \eqref{eq:criterion} is implied.
\end{cor}

\begin{proof}
We have $Q(R)\geq cR^a$ and choose $W(R)=C R^b$ for large $R$.  The first integrand of
\eqref{eq:criterion} is $O(R^{b/2-a})$, which is integrable
exactly when $a>1+b/2$. The second integrand is $O(R^{-a-1})$ and is integrable as well.
\end{proof}

\begin{rem}[Anisotropic polynomials]
For even integers $p_j\geq2$, let
$$
q(x_1,\ldots,x_d)=\sum_{j=1}^d x_j^{p_j}.
$$  
Put $p_-:=\min_jp_j$ and $p_+:=\max_jp_j$.  For large $R$ there exist constants 
$c_{0}, c_{1}$ with
$$
c_{0} R^{p_-} \leq Q(R) \leq c_{1} R^{p_-}.
$$
Moreover, $W(R)=CR^{p_+}$ is an admissible
majorant.  Consequently the criterion holds whenever
$p_->1+p_+/2$.  For example, $x^6+y^8+z^8$ satisfies it.
For $x^4+y^6+z^8$ these particular bounds do not pass the
test; this observation alone makes no assertion about the
potential's intrinsic ultracontractivity.
\end{rem}
\ \\
Proposition \ref{prp:harmonic_oszillator} demonstrates that \eqref{eq:criterion} cannot be satisfied 
by confining potentials bounded above by $|x|^2$ at infinity. In particular, our criterion does not apply to the harmonic 
oscillator. The following result demonstrates 
that a logarithmic correction to quadratic growth is sufficient for intrinsic ultracontractivity.

\begin{cor}[Logarithmic growth]\label{cor:logs} \ \\
Let $\gamma>2$ and $1+\frac{\gamma}{2} < \alpha \leq \gamma$. Suppose
$$
c |x|^2(\ln |x|)^{\alpha} \leq q(x) \leq C |x|^2(\ln |x|)^{\gamma}
$$
for large $|x|$. Then \eqref{eq:criterion} holds.  In particular, it holds for
$q(x)\asymp |x|^2(\ln |x|)^\alpha$ with $\alpha>2$.
\end{cor}

\begin{proof}
Choose $W(R)=C R^2(\ln R)^\gamma$ for large $R$.
The first integrand in \eqref{eq:criterion} is bounded by
$C/[R(\ln R)^{\alpha-\gamma/2}]$, which is integrable
if $\alpha-\gamma/2>1$.  The second is
$O(1/[R^3(\ln R)^\alpha])$, hence integrable.
\end{proof}

\begin{rem}[Iterated logarithmic growth] \ \\
Corollary \ref{cor:logs} extends naturally to potentials involving iterated logarithms to include confining 
potentials much closer to $|x|^{2}$ at infinity. For instance, suppose that, for sufficiently large $|x|$,
$$
q(x)\asymp |x|^2(\ln |x|)^2 (\ln\ln |x|)^\beta, \qquad \beta > 2.
$$
Choosing an increasing radial majorant $W$ of the same growth order, the first integral in 
\eqref{eq:criterion} is bounded by a constant multiple of
$$
\int^{\infty}_{R_{0}} \frac{1}{R\ln R(\ln\ln R)^{\beta/2}} \d R
$$
which is finite precisely when $\beta>2$ where radius $R_{0}$ is sifficiently large.
The second integral in \eqref{eq:criterion} is finite as well.
More generally, let $\ln_{1} r= \ln r$ and $\ln_{j+1}r=\ln( \ln_{j} r)$. For every $n\in\mathbb N$, 
Theorem \ref{th:criterion} applies to potentials satisfying
$$
q(x)\asymp |x|^2 \prod_{j=1}^{n-1}(\ln_{j} |x|)^2 (\ln_{n} |x|)^\gamma, \qquad \gamma >2,
$$
for sufficiently large $|x|$. Indeed, the first integrability condition follows from
$$
\int^{\infty}_{R_{0}} \frac{1}{h(R)} \d R <\infty
$$
for $h(R) = R \, ( \prod_{j=1}^{n-1} \ln_{j} R ) \, (\ln_{n} R)^{\gamma/2}$ and radius $R_{0}$ sifficiently large. The second condition follows directly from the growth estimates.
\end{rem}

\begin{cor}[Mixed polynomial-logarithmic growth] \ \\
Suppose that, for all sufficiently large $|x|$,
$$
c |x|^{p}(\ln |x|)^\alpha \leq q(x)\leq C |x|^\beta,
$$
where $c,C>0$, $\beta>2$ and either
\begin{equation*}
\begin{aligned}
\text{i)}\quad &1+\frac{\beta}{2}<p<\beta
&&\text{if }\alpha\leq 1,\\[2mm]
\text{ii)}\quad &1+\frac{\beta}{2}\leq p<\beta
&&\text{if }\alpha>1.
\end{aligned}
\end{equation*}
Then \eqref{eq:criterion} is implied.
\end{cor}

\begin{proof}
We have $Q(R) \geq c R^p(\ln R)^\alpha$ for sufficiently large $R$ and choose
$W(R)=C R^\beta$. The first integral in \eqref{eq:criterion} is bounded by a constant multiple of
$$
\int_{R_{0}}^\infty R^{\beta/2-p}(\ln R)^{-\alpha} \d R.
$$
This integral converges if
$p > 1+\beta/2$ for every $\alpha \in \R$ and also in the critical case $p=1+\beta/2$ since $\alpha>1$.
Moreover,
$$
\frac{W'(R)}{W(R)Q(R)} \leq \frac{\beta}{cR^{p+1}(\ln R)^\alpha},
$$
which is integrable since $p>0$. Thus \eqref{eq:criterion} is true and the assertion follows.
\end{proof}

\begin{rem}
The mixed polynomial-logarithmic growth conditions are closely related to the framework of 
Alziary and Takáč \cite{AlziaryTakac09}. In particular, consider the critical case
$$
c r^{1+\beta/2}(\ln r)^\alpha \leq q(x) \leq Cr^\beta, \qquad \beta>2, \quad \alpha>1.
$$
Choosing
$$
Q(r)=Cr^\beta, \qquad P(\xi)=c_{0} \xi^\alpha
$$
for sufficiently large $\xi$ with a suitable constant $c_{0} > 0$, one obtains
$$
r\sqrt{Q(r)}\,P(\ln Q(r)) \leq q(x) \leq Q(r).
$$
Moreover,
$$
\int^\infty\frac{1}{P(\xi)} \d \xi < \infty \qquad\Longleftrightarrow\qquad \alpha>1.
$$
Thus Hypothesis $(H_{q}^{\prime})$ and Theorem 3.1 of \cite{AlziaryTakac09} apply.
\end{rem}

\begin{rem}[Iterated logarithmic in lower growth bounds] \ \\
Again the preceding result extends to lower growth bounds involving 
iterated logarithms. In particular, suppose that, for sufficiently large $|x|$,
$$
c|x|^p ( \ln |x| )^{\alpha} ( \ln\ln |x| )^{\gamma} \leq q(x) \leq C |x|^{\beta}
$$
where $c,C >0$ and $\beta > 2$. In the critical case $p=1+\beta/2$, 
\eqref{eq:criterion} holds whenever $\alpha>1$ and $\gamma \in \R$ or $\alpha=1$ and $\gamma>1$. 
Indeed, choosing $W(R)=C R^{\beta}$ for sufficiently large $R$, the first integrability condition reduces to
$$
\int^{\infty} \frac{1}{R(\ln R)^\alpha (\ln\ln R)^\gamma} \d R <\infty,
$$
while the second condition is readily verified. More generally, writing $\ln_{1} r = \ln r$ and 
$\ln_{j+1} r = \ln ( \ln_{j} r)$, the same argument applies to potentials satisfying
$$
c |x|^{1+\beta/2} \prod_{j=1}^{n-1}\ln_{j} |x| \, (\ln_n|x|)^{\gamma} \leq q(x) \leq C|x|^\beta, \qquad \gamma > 1,
$$
for any fixed $n \in \N$.
\end{rem} 
\ \\
The preceding examples show that our potential criterion \eqref{eq:criterion} recovers the
polynomial and logarithmic growth conditions of Alziary and Tak\'a\v{c} \cite{AlziaryTakac09}.
However, the growth condition $(H_{q})$ of $q$ in the main result, Theorem 3.1, in \cite{AlziaryTakac09} reads:
\begin{equation*}
I_{A}(|x|) P \bigl( \ln I_{A}(|x|) \bigr) \leq q(x) \leq A(|x|),
\end{equation*}
for all sufficiently large $|x|$ with 
$$
I_{A}(r)= \int_{r_{0}}^{r} \sqrt{A(s)} \d s,
$$
where $A$ is a suitable radial majorant and $P$ is a positive increasing function subject to additional
assumptions, including
$$
\int^{\infty} \frac{1}{P(s)} \d s < \infty.
$$
The class of potentials $q$ studied in \cite{AlziaryTakac09} is restricted by the specific choice of the lower bound. 
The next example demonstrates that our integral condition in Theorem \ref{th:criterion} can also accommodate
isolated, increasingly deep reductions of the exterior minimum. In contrast, the pointwise lower comparison 
required by the radial hypothesis $(H_q)$ of Alziary and Tak\'a\v{c} fails. 

\begin{prp}\label{prop:oscillatory_counterexample}
For every $d \geq 2$ there exists a confining potential $q \colon \R^{d} \to [0,\infty)$ 
satisfying the hypothesis of Theorem \ref{th:criterion}, but not the
radial comparison hypothesis $(H_q)$ of Alziary and Tak\'a\v{c}.
Consequently, its Schrödinger semigroup is intrinsically ultracontractive by Theorem \ref{th:criterion}.
\end{prp}

\begin{proof}
Define a function
$\eta\in C_c^\infty( \R )$ with $\supp \eta \subset (-1,1)$, $0 \leq \eta \leq 1$ and $\eta (0)=1$.
Furthermore, set
$$
L(t) = t^{2} - \sum_{n \in \N} (t^2-n^2) \eta( t - 2^{n} )
$$
for $t > 0$. The supports of the summands are pairwise disjoint, so $L$ is smooth.
For any fixed $n_{0} \in \N$ and $t \in (2^{n_{0}} - 1, 2^{n_{0}} + 1)$ we obtain
$$
L(2^{n_{0}}) = n_{0}^{2} \leq L(t) = (1 - \eta( t - 2^{n_{0}} ))t^{2} + n_{0}^{2} \eta( t - 2^{n_{0}} ) \leq t^{2}
$$
since $t > 2^{n} -1 \geq n$. Moreover, $L(t)=t^{2}$ if $t \notin (2^{n} - 1, 2^{n} + 1)$ for every $n \in \N$.
Writing $x = ( x_{1}, \ldots , x_{d} )$ and set, for all sufficiently large $|x|$,
\begin{equation}\label{eq:oscillatory_potential}
q(x) = |x|^{3} L( \ln |x| )+|x|^{2} x_{1}^{2}.
\end{equation}
Extend this expression smoothly to a strictly positive function on $\R^{d}$. The resulting potential is
nonnegative and confining.  Also,
\begin{equation}\label{eq:potential_ineq_infinity}
|x|^{3} L( \ln |x| )\leq q(x) \leq C |x|^{4} \qquad ( |x| \text{ sufficiently large} ),
\end{equation}
where the upper bound follows from $L(t)\leq t^{2}$. In particular, 
$W(R)=C R^{4}$ is an admissible increasing radial majorant with
$$
\frac{W^{\prime}( R )}{W(R)^{3/2}} \to 0.
$$
We verify the integral conditions next.

\begin{enumerate}[i)]
\item Let $R > 0$ be such that $\ln(R) \notin (2^{n} -1, 2^{n} + 1)$ for any $n \in \N$. Then we obtain
$L( \ln R ) = (\ln R)^{2}$ and 
$$
\frac{\sqrt{W(2R)}}{Q(R)} \leq K \frac{1}{R(\ln R)^{2}}
$$
for a constant $K > 0$ by \eqref{eq:potential_ineq_infinity}.
\item Let $R > 0$ be such that $\ln(R) \in (2^{n_{0}} -1, 2^{n_{0}} + 1)$ for a $n_{0} \in \N$. We derive
 $L( \ln R ) \geq n_{0}^{2}$ and 
$$
\frac{\sqrt{W(2R)}}{Q(R)} \leq \frac{K}{n_{0}^{2}} \frac{1}{R} \leq \frac{D}{n_{0}^{2}}
$$
for constants $K, D > 0$ by \eqref{eq:potential_ineq_infinity}.
\end{enumerate}
Consequently, there are constants $K,D > 0$ such that
\begin{align*}
\int_{R_{0}}^{\infty} \frac{\sqrt{W(2R)}}{Q(R)} \d R & \leq 
K \int_{R_{0}}^{\infty} \frac{1}{R(\ln R)^{2}} \d R + \sum_{n \in \N} 
\int_{\mathrm{e}^{2^{n} - 1}}^{\mathrm{e}^{2^{n} + 1}} \frac{\sqrt{W(2R)}}{Q(R)} \d R \\
& \leq K \int_{R_{0}}^{\infty} \frac{1}{R(\ln R)^{2}} \d R + D \sum_{n \in \N} \frac{1}{n^{2}} < \infty.
\end{align*}
Furthermore, $Q(R) \geq cR^3$ for sufficiently large $R$, so that
$$
\int_{R_0}^\infty\frac{W'(R)}{W(R)Q(R)}\,\mathrm dR
 \leq C\int_{R_0}^\infty R^{-4}\,\mathrm dR<\infty.
$$
Thus all the hypotheses of Theorem \ref{th:criterion} are satisfied. It remains to show that $(H_q)$ cannot hold. 
Suppose, to the contrary, that there exist a radial majorant $A$ and an increasing function $P$ as required by 
$(H_q)$, in particular
\begin{equation*}
\begin{aligned}
\text{i)} \quad & I_{A}(|x|)P(\ln I_{A}(|x|))\leq q(x)\leq A(|x|),\\[1ex]
\text{ii)}\quad & I_{A}(|x|) = \int_{R_{0}}^{|x|} \sqrt{A(s)} \d s,\\[1ex]
\text{iii)}\quad & \int^{\infty} \frac{1}{P(t)} \d t < \infty.
\end{aligned}
\end{equation*}
For sufficiently large $R > 0$ we obtain 
$$
A(R) \geq q(R,0, \ldots,0) = R^{3} L(\ln R) + R^{4} \geq R^{4}
$$
which implies $I_{A}(R) \geq cR^3$. For $x = (0, \mathrm{e}^{2^{n}}, 0, \ldots, 0)$ and $n \in \N$ large 
we have
$$
c \ \mathrm{e}^{3 \cdot 2^{n}} P ( 3 \cdot 2^{n} + \ln(c) ) \leq 
I_{A}( \mathrm{e}^{2^{n}} )P(\ln I_{A}( \mathrm{e}^{2^{n}} )) \leq q (0, \mathrm{e}^{2^{n}}, 0, \ldots, 0) = 
\mathrm{e}^{3 \cdot 2^{n}} L( 2^{n} ) = \mathrm{e}^{3 \cdot 2^{n}} n^{2}.
$$
Consequently, 
$$
P ( 3 \cdot 2^{n} + \ln(c) ) \leq \frac{1}{c} n^2
$$
for large $n \in \N$. But then
$$
\int^\infty \frac{1}{P(t)} \d t \geq \sum_{n \geq n_{1}} \int_{3 \cdot 2^{n-1} + \ln(c) }^{3 \cdot 2^{n} + \ln(c)} \frac{1}{P(t)} \d t
\geq k \sum_{n\geq n_{1}} \frac{2^{n}}{n^{2}} = \infty
$$
since $P(t) \leq P ( 3 \cdot 2^{n} + \ln(c) )$ holds for every $t \in (3 \cdot 2^{n-1} + \ln(c), 3 \cdot 2^{n} + \ln(c) )$.
Thus $(H_q)$ fails for every admissible radial majorant $A$ of $q$.
\end{proof}
\ \\
Proposition \ref{prop:oscillatory_counterexample} shows that our potential criterion applies beyond the radial 
comparison hypothesis of Alziary and Tak\'a\v{c}. Now we consider the converse situation. The following example 
demonstrates that their hypothesis $(H_{q})$ may be satisfied 
even when neither our potential criterion \eqref{eq:criterion} nor the underlying weighted Nash 
integrability \eqref{gen_Nash_integrability} condition applies.

\begin{prp}\label{prp:q=e^r}
Let $d\geq 1$ and let $q \colon \R^{d} \to [0,\infty)$ be a continuous, nonnegative, confining potential satisfying
$q(x) = \exp(|x|)$ for all sufficiently large $|x|$. Then $q$ satisfies the radial comparison hypothesis
$(H_q)$ of Alziary and Tak\'a\v{c} \cite{AlziaryTakac09}. Consequently, the associated Schrödinger semigroup is 
intrinsically ultracontractive by their Theorem 3.1. However, neither the hypotheses of Theorem \ref{th:criterion}
nor the integrability condition \eqref{gen_Nash_integrability} of Theorem \ref{Main_Theorem} are satisfied.
\end{prp}

\begin{proof}
We first verify the hypothesis $(H_q)$ of Alziary and Tak\'a\v{c}. For sufficiently large $R_{0} > 0$, set
$A(R) = \mathrm{e}^{R}$ and $P(t)=\frac{1}{8} \mathrm{e}^{t}$. Then
$$
I_{A}(R) = \int_{ R_{0} }^{R} \sqrt{A(s)} \d s  = 2 \left( \mathrm{e}^{R/2} - \mathrm{e}^{R_{0}/2}\right).
$$
In particular,
$$
I_{A}(R)P(\ln I_{A}(R)) = \frac{1}{8} I_{A} (R)^{2} \leq \frac{1}{2} \mathrm{e}^{R} \leq q(x) = A(R)
$$
whenever $|x|=R>R_0$. The function $P$ is continuous, strictly increasing,
and satisfies
$$
\int_{0}^{\infty} \frac{1}{P(t)} \d t = 8 < \infty.
$$
Furthermore, for every $\gamma\in(1,2]$,
$$
\int_{R_{0}}^\infty \left| \frac{\mathrm{d}}{\mathrm{d}R} W(R)^{-1/2} \right|^{\gamma}
\sqrt{W(R)} \d R = 2^{-\gamma} \int_{R_{0}}^\infty \mathrm{e}^{-(\gamma-1)R/2} \d R <\infty.
$$
Thus $(H_{q})$ holds, and intrinsic ultracontractivity follows from Theorem 3.1 of Alziary and Tak\'a\v{c}.
We next show that Theorem \ref{th:criterion} is not applicable. For sufficiently large $R$, we have
$$
Q(R) = \inf_{|x|\geq R} q(x) = \mathrm{e}^{R}.
$$
Let $W$ be any radial majorant satisfying
$q(x) \leq W(|x|)$ outside a sufficiently large ball. Then
$W(2R)\geq e^{2R}$ and consequently
$$
\frac{\sqrt{W(2R)}}{Q(R)} \geq 1.
$$
Therefore,
$$
\int_{R_{0}}^\infty \frac{\sqrt{W(2R)}}{Q(R)} \d R = \infty.
$$
Hence \eqref{eq:criterion} fails for every admissible radial majorant and Theorem \ref{th:criterion} 
cannot be applied. It remains to show that the integrability condition \eqref{gen_Nash_integrability} of 
Theorem \ref{Main_Theorem} also fails. Choose $a \in (0,2)$ and define
$\psi(x)=\exp(-a \mathrm{e}^{|x|/2} )$ outside a sufficiently large ball. Then
$\psi$ is a positive supersolution of $H$ with energy $0$ outside a sufficiently large ball.
By Agmon's comparison principle, Theorem \ref{comparision_principle}, we obtain
$$
\varphi(x) \leq C \exp (- a \mathrm{e}^{|x|/2} )
$$
for all sufficiently large $|x|$. Recall that
$m(R) = \min_{|x| \leq R}\varphi(x)$ and
$$
S(R)=a_{d}^{-d/2} m(2R)^{-2} Q(R)^{d/2}.
$$
Since $m(2R) \leq C \exp(- a \mathrm{e}^{R} )$ we conclude that
$$
S(R) \geq c \exp \left( 2a \mathrm{e}^{R} + \frac{d}{2} R \right) \geq c\exp(2a \mathrm{e}^{R}).
$$
Now let $s$ be sufficiently large. If $R\geq R_{0}$ satisfies $S(R)\leq s$, then, for all sufficiently large such $R$,
$$
c \exp(2a \mathrm{e}^{R})\leq s,
$$
which implies
$$
Q(R) = \mathrm{e}^{R} \leq \frac{1}{2a} \ln(s/c) \leq C \ln s
$$
for a sufficient constant $C > 0$. By Definition \ref{beta_dfn},
$$
\beta(s) = \frac{1}{2} \sup \left\{ Q(R) \ : \ R \geq R_{0},\ S(R) \leq s \right\}.
$$
Consequently, $\beta(s)\leq C\ln s$ for all sufficiently large $s$. It follows that
$$
\int_{S( R_{0} )}^{\infty} \frac{1}{s\beta(s)} \d s \geq \frac{1}{C} \int_{s_{0}}^{\infty} \frac{1}{s\ln s} \d s = \infty.
$$
Thus the integrability condition \eqref{gen_Nash_integrability} of Theorem \ref{Main_Theorem} fails.
\end{proof}

\begin{rem}
Propositions \ref{prop:oscillatory_counterexample} and \ref{prp:q=e^r} show that 
neither our weighted Nash integrability criterion nor the radial comparison 
hypothesis $(H_q)$ of Alziary and Takáč implies the other. Thus, although both approaches establish intrinsic 
ultracontractivity, their sufficient conditions are, in general, incomparable.
\end{rem}

\section{Rosen's Inequality}\label{sec:Rosen_inequality}

Traditionally, Rosen's inequalities were extremely important for implying logarithmic Sobolev inequalities 
which were then used to prove intrinsic ultracontractivity of Schrödinger semigroups  
$( \mathrm{e}^{-tH} )_{ t \geq 0 }$ for $H = -\Delta + q(x)$ in $\mathrm{L}^{2}(\R^{d})$. In particular, 
Rosen's inequalities assert that
\begin{equation}\label{Rosen_inequ}
\forall \varepsilon > 0 \ \exists \gamma_{\varepsilon} \in \R \ : \ - \ln \left( \varphi (x) \right) \leq \varepsilon q(x) + \gamma_{\varepsilon} 
\qquad ( x \in \R^{d} ).
\end{equation}
In this section we compare our integrability condition \eqref{gen_Nash_integrability} with Rosen's inequality.
We will see that the former actually implies the latter. Conversely, an anisotropic separable polynomial potential 
satisfies Rosen's inequality but fails \eqref{gen_Nash_integrability}. Therefore the Nash integrability is 
a \emph{strictly stronger} condition on $q$ than Rosen's inequalities.
This does not make the corresponding proofs of intrinsic ultracontractivity identical. 
However, our method establishes smoothing through a localized energy inequality and a scalar differential
argument without using Rosen's or logarithmic Sobolev inequalities as steps in that proof. Finally, please notice 
that all constants and functions in this section are taken from Definition \ref{beta_dfn}. 

\begin{lem}\label{lem:threshold}
If $R\geq R_{0}$, then $\beta(s) \leq \frac{1}{2}Q(R)$ for every $s \in [S(R_{0}), S(R)]$.
\end{lem}

\begin{proof}
Let $R\geq R_{0}$ and $s \in [ S(R_{0}), S(R) ]$ be arbitrary but fixed.
If $T$ is an admissible radius in the supremum defining $\beta(s)$, then $S(T)\leq s$. 
Consequently, 
$$
S(T) \leq s \leq S(R).
$$
Then $T \leq R$ is implied since $S$ is nondecreasing by Remark \ref{S_nondecreasing}. 
Furthermore, $Q$ is also nondecreasing and hence $Q(T) \leq Q(R)$. 
Taking the supremum over all admissible $T$ proves the claim.
\end{proof}

\begin{thm}[Nash integrability implies Rosen]\label{th:forward} \ \\
If $q$ satisfies the integrability condition \eqref{gen_Nash_integrability},
then 
\begin{equation}\label{eq:strong}
 \frac{-\log m(2R)}{Q(R)}\longrightarrow0
 \qquad(R\to\infty)
\end{equation}
is implied. Consequently, $q$ and $\varphi$ satisfy Rosen's inequality
\eqref{Rosen_inequ} for every $\varepsilon>0$.
\end{thm}

\begin{proof}
\begin{enumerate}[i)]
\item Let $R$ be sufficiently large that $S(R) \geq S(R_{0})^{2}$ and $S(R) \geq 1$.
On the interval 
$$
\sqrt{S(R)} \leq s  \leq S(R)
$$ 
Lemma \ref{lem:threshold} gives $1/\beta(s) \geq 2/Q(R)$.
Therefore,
\begin{equation}\label{eq:tail}
\int_{\sqrt{S(R)}}^{\infty} \frac{1}{s\beta(s)} \d s \geq \int_{\sqrt{S(R)}}^{S(R)}\frac{1}{s\beta(s)} \d s
\geq\frac{2}{Q(R)} \int_{\sqrt{S(R)}}^{S(R)}\frac{1}{s} \d s
 =\frac{\ln S(R)}{Q(R)} \geq 0.
\end{equation}
The integral on the left side of \eqref{eq:tail} exists by \eqref{gen_Nash_integrability} and 
for $R \to \infty$ we conclude that
\begin{equation}\label{eq:logS}
 \frac{\ln S(R)}{Q(R)} \longrightarrow 0.
\end{equation}
Consequently, \eqref{eq:logS} implies \eqref{eq:strong} since
$$
\ln S(R) = - \frac{d}{2} \ln (a_{d}) - 2 \ln \left( m(2R) \right) + \frac{d}{2} \ln \left( Q(R) \right).
$$

\item Fix $\varepsilon>0$. By \eqref{eq:strong}, there is
$R_\varepsilon > 0$ such that
$$
- \ln m(2R) \leq \varepsilon Q(R)
$$
whenever $R\geq R_\varepsilon$. For every $x \in \R^{d}$ we obtain
$$
\varphi(x) \geq m(|x|) \qquad \text{ and } \qquad q(x) \geq Q(|x|/2).
$$
Thus,
\begin{equation}\label{eq:outside}
- \ln \left( \varphi(x) \right) \leq -\ln \left( m(|x|) \right) \leq \varepsilon Q(|x|/2) \leq \varepsilon q(x)
\end{equation}
for every $|x| \geq 2R_\varepsilon$. Finally, continuity and strict positivity of $\varphi$ imply
that $- \ln (\varphi) -\varepsilon q$ is bounded above on the remaining compact ball. Choosing $\gamma_\varepsilon$ to
cover that bound proves \eqref{Rosen_inequ} everywhere.
\end{enumerate}
\end{proof}
\ \\
The convergence \eqref{eq:strong} is a uniform statement on expanding
balls: the worst value of $-\ln \varphi$ in $B_{2R}(0)$ grows sublinearly relative 
to the smallest value of $q$ outside $B_{R}(0)$. Rosen's inequality follows by evaluating this bound
at a point with \(|x|=2R\). In particular, it is impossible to satisfy \eqref{gen_Nash_integrability} while
failing Rosen's inequality. The converse fails even for a smooth polynomial potential. 

\begin{thm}\label{th:converse}
In $\R^{3}$, let $q(x,y,z) = x^{4} + y^{6} + z^{8}$. Then $q$ satisfies Rosen inequalities \eqref{Rosen_inequ}, 
but fails our integrability condition \eqref{gen_Nash_integrability}.
\end{thm}

\begin{proof}
\begin{enumerate}[i)]
\item The operator $-\Delta + q(x, y, z)$ separates into three one-dimensional 
operators $- \d^{2}/\d x^{2} + |x|^{p}$, with $p=4,6,8$. Consequently, its
ground state is a product
$\varphi(x,y,z)=\varphi_{4}(x)\varphi_{6}(y)\varphi_{8}(z)$
up to a positive normalization factor.

\item By the classical Liouville--Green (WKB) asymptotic
theory for second-order differential equations
(see, e.g., \cite{Olver1974}), the positive ground
state $\varphi_p$ of
$- \d^2 / \d s^2 + |s|^p$
satisfies
\begin{equation}\label{eq:1d-bounds}
c_p e^{- C_{p} |s|^{1+p/2}} \leq \varphi_p(s) \leq c_{p}^{\prime} e^{- C_{p}^{\prime} |s|^{1+p/2}}, \qquad s \in \R,
\end{equation}
for suitable positive constants.

\item The lower estimates in \eqref{eq:1d-bounds} imply
\begin{equation}\label{eq:rosen-example}
 -\ln \varphi(x,y,z) \leq C \left( 1 + |x|^{3} + |y|^{4} + |z|^{5} \right).
\end{equation}
Since $3<4$, $4<6$ and $5<8$, for every $\varepsilon>0$ there exists a constant 
$C_\varepsilon>0$ such that
$$
C\left(|x|^3+|y|^4+|z|^5\right) \leq \varepsilon \left(x^4+y^6+z^8 \right) + C_\varepsilon
$$
for all $(x,y,z)\in\R^3$. To see this, let $\varepsilon > 0$ be fixed. Then there exists a radius $R_{\varepsilon}>0$ such
that
$$
C|x|^{3} \leq \varepsilon x^{4}
$$
for every $|x| \geq R_{\varepsilon}$. Furthermore $x \mapsto C|x|^{3}$ is bounded by $\gamma_{\varepsilon} = C R_{\varepsilon}^{3}$
on the compact ball $|x| \leq R_{\varepsilon}$. Hence,
$$
C|x|^{3} \leq \varepsilon x^{4} + \gamma_{\varepsilon}
$$
in $\R$. Applying the same argument to the remaining coordinates and combining the resulting constants, we conclude 
from \eqref{eq:rosen-example} that
$$
-\ln\varphi(x,y,z) \leq \varepsilon q(x,y,z)+\gamma_\varepsilon
$$
for every $(x,y,z)\in\mathbb R^3$, proving Rosen's inequality \eqref{Rosen_inequ}.

\item We now examine $S$. For $R$ sufficiently large we have $Q(R) \geq 1$ and 
$$
m(2R) \leq \varphi(0,0,2R) \leq k e^{-KR^{5}}
$$
by the upper estimate in \eqref{eq:1d-bounds} for $\varphi_{8}$ with suitable constants $k, K > 0$. Consequently,
\begin{equation}\label{eq:S(R)-bound}
S(R) \geq a_{d}^{-d/2} k^{-2} e^{2KR^{5}}.
\end{equation}

\item Next we show
$$
\beta(s) \leq c \left( \ln(s) \right)^{\frac{4}{5}}
$$
for $s$ sufficiently large and a constant $c > 0$. Let $R_1\geq R_0$ be sufficiently large such that \eqref{eq:S(R)-bound}
holds for every $R\geq R_1$. For large $s$ and $R\geq R_1$ with $S(R) \leq s$ we obtain
$$
c_{0} e^{2KR^5} \leq S(R)\leq s
$$
for some constant $c_0>0$. Hence, $c_{0} e^{2KR^5} \leq s$ implies $2KR^{5} \leq \ln s$.
Consequently,
$$
R \leq \alpha(\ln s)^{1/5}
$$
for a suitable constant $\alpha>0$. Furthermore, 
$$
Q(R) = \inf_{|x| \geq R} q(x) \leq q(R,0,0) = R^{4}
$$
for every $R \geq R_{0}$. Since $Q$ is nondecreasing we conclude
\begin{align*}
\beta(s) & = \frac{1}{2} \sup \{ Q(R) \ : \ R \geq R_{0}, S(R) \leq s \} \leq \frac{1}{2} \sup \{ Q(R) \ : \ R \geq R_{1}, S(R) \leq s \} \\
& \leq \frac{1}{2} \sup \{ R^{4} \ : \ R \geq R_{1}, S(R) \leq s \} \leq \frac{\alpha^{4}}{2} \left( \ln (s) \right)^{\frac{4}{5}}
\end{align*}
for large $s$. Moreover, $\beta(s) \leq a_{d} s^{2/d} m(2R_{0})^{4/d}$ holds for every $s \geq S(R_{0})$ by 
Remark \ref{S_nondecreasing}. Hence, there exists a constant $s_{0} \geq S(R_{0})$ such that
$$
\int_{S(R_{0})}^{\infty} \frac{1}{s\beta(s)} \d s \geq 
\frac{1}{a_{d} m(2R_{0})^{4/d}} \int_{S(R_{0})}^{s_{0}}  \frac{1}{s^{1+2/d}} \d s + 
\frac{2}{\alpha^{4}} \int_{s_{0}}^\infty \frac{1}{s(\log s)^{4/5}} \d s =\infty
$$
as asserted.
\end{enumerate}
\end{proof}

\appendix

\section{Agmon's version of the comparison principle} \label{Appendix_comparison_principle}

Let $h$ be the quadratic form of Section \ref{Definition_h_H} 
with the associated operator $H$ on $\mathrm{L}^{2} \left( \R^{d} \right)$.\\

\begin{dfn} \label{Definition_sub_supersolution}
Let $U \subseteq \R^{d}$ be an open set.
\begin{enumerate}[a)]
\item The local quadratic form domain $D_{loc}^{U}(h)$ is given by
\begin{equation}
D_{loc}^{U}(h) = \left\{ u \in \mathrm{L}^{2}_{loc} \left( U \right) \ : \ \chi u \in D(h) \text{ for every } 
\chi \in C_{c}^{\infty}\left( U \right) \right\}.
\end{equation}
It is the vector space of functions that are locally in $D(h)$.
\item $u$ is a supersolution of $H$ in $U$ with energy $E$, if $u \in D_{loc}^{U}(h)$ and
\begin{equation}
h\left( u, \xi \right) - E \langle u, \xi  \rangle \ \geq \ 0 
\end{equation}
are satisfied for every non-negative $\xi \in C_{c}^{\infty}\left( U \right)$. Please note that we have slightly abused 
notation here since $u$ might not be contained in $D(h)$ but we understand  
$h\left( u, \xi \right)$ as 
$\langle \nabla u, \nabla \xi \rangle + \langle q(x)u, \xi \rangle$.
\item $u$ is a subsolution of $H$ in $U$ with energy $E$, if $u \in D_{loc}^{U}(h)$ and
\begin{equation}
h\left( u, \xi \right) - E \langle u, \xi  \rangle \ \leq \ 0 
\end{equation}
are satisfied for every non-negative $\xi \in C_{c}^{\infty}\left( U \right)$.\\
\end{enumerate}
\end{dfn}

\begin{thm}[Agmon's version of the comparison principle] \label{comparision_principle} \ \\
Let $R > 0$ and $u$ be a positive supersolution of $H$ with energy $E$ in a neighborhood of infinity 
$\Omega_{R} = \left\{ x \in \R^{d} \ : \ |x| > R \right\}$. Furthermore, let $v$ be a subsolution of $H$ in 
$\Omega_{R}$ with energy $E$ such that
\begin{equation}\label{L^2_property_Agmon}
\liminf_{N \to \infty} \left( \frac{1}{N^{2}} \int_{N \leq |x| \leq \alpha N} \left| v \right|^{2} \d x \right) = 0
\end{equation}
holds for some $\alpha > 1$. If for some $\delta > 0$ and $0 \leq C < \infty$ one has
\begin{equation}\label{boundary_property_Agmon}
v(x) \ \leq \ Cu(x) 
\end{equation} 
on the annulus $R < |x| \leq R + \delta$, then $v(x) \ \leq \ Cu(x)$ holds for almost every $x \in \Omega_{R}$.\\
\end{thm}

\begin{proof}
See \cite[Theorem 2.7, p. 11]{Hundertmark_Jex_Lange_2023}.
\end{proof}

\begin{rem} \label{Remark_comparision_principle} \ 
In its original form  \cite{Agmon85}
Agmon assumes that the supersolution $u$ as well as the subsolution $v$ are both continuous in $\overline{\Omega_{R}}$. 
However, this additional assumption of $u$ and $v$ being continuous are only made to guarantee that
condition (\ref{boundary_property_Agmon}) holds for a constant $C = c_{2}/c_{1}$ with 
$c_{1} = \inf_{R \leq |x| \leq R+ \delta} u(x)$ and $c_{2} = \sup_{R \leq |x| \leq R+ \delta} \left| v(x) \right|$ and arbitrary $\delta > 0$.
Please see Remark 2.9 on page 12 in \cite{Hundertmark_Jex_Lange_2023} for further details.
\end{rem}

\section*{Declaration of generative AI and AI-assisted technologies in the manuscript preparation process}
During the preparation of this work, the authors used ChatGPT (OpenAI) to assist in discussing mathematical arguments, reviewing proofs, structuring the manuscript, identifying relevant literature, and improving the clarity and readability of the text. The authors critically reviewed and revised the output and take full responsibility for the content of the published article.

\bibliography{references}
\bibliographystyle{plain}

\end{document}